\documentclass[12pt]{amsart}
\usepackage[T1]{fontenc}
\usepackage[utf8]{inputenc}
\usepackage{lmodern,microtype}
\usepackage[margin=1.05in]{geometry}
\usepackage{amsmath,amssymb,amsthm,mathtools,mathrsfs}
\usepackage{enumitem,xcolor}
\usepackage{bookmark}
\numberwithin{equation}{section}
\newtheorem{theorem}{Theorem}[section]
\newtheorem{proposition}[theorem]{Proposition}
\newtheorem{lemma}[theorem]{Lemma}
\newtheorem{corollary}[theorem]{Corollary}
\newtheorem{maintheorem}{Theorem}

\theoremstyle{definition}

\theoremstyle{remark}\newtheorem{remark}[theorem]{Remark}

\DeclareMathOperator{\Ric}{Ric}
\DeclareMathOperator{\Scal}{Scal}
\DeclareMathOperator{\tr}{tr}
\DeclareMathOperator{\Vol}{Vol}

\DeclareMathOperator{\Rm}{Rm}

\newcommand{\Htp}{\mathcal H_{t,p}}

\newcommand{\C}{\mathbb C}

\newcommand{\norm}[1]{\lVert#1\rVert}

\title[Higher order estimates for cscK]{Higher order estimates for cscK metrics near the canonical class}
\author{Wangjian Jian and Yalong Shi}
\date{\today}
\begin{document}
\begin{abstract}
We prove local higher order estimates for cscK metrics on compact K\"ahler manifolds with semiample canonical
bundle and intermediate Kodaira dimension, when the class approaches the canonical class. On regular tubes, we obtain an
asymptotic expansion relative to the base part of the metric. When the
fibration is smooth, this gives a full expansion with coefficients
independent of the collapsing parameter. 
\end{abstract}
\maketitle

\tableofcontents

\section{Introduction}\label{sec:introduction}

Let $X^n$ be a compact connected K\"ahler manifold with semiample
canonical bundle, and let $\pi:X\to B$ be its Iitaka
fibration with connected fibers, where $B$ is an $m$-dimensional normal projective variety. We assume
$$
 0<m=\dim B<n,
$$
and we denote by $r=n-m$ the dimension of the fibers.
Write $B^\circ$ for the smooth
locus over which $\pi$ is a submersion and $X^\circ=\pi^{-1}(B^\circ)$.
Fix a K\"ahler class $\gamma$. Jian-Shi-Song \cite{JSS} proved that
$X$ admits a unique constant scalar curvature K\"ahler metric in
$2\pi c_1(K_X)+t\gamma$ for all sufficiently small $t>0$. They
conjectured that these metrics converge to the metric completion of the Song-Tian canonical
metric on the base, both smoothly away from the singular fibers and
globally in the Gromov-Hausdorff topology
\cite[Conjecture 1.1]{JSS}. 
For cscK metrics in the noncollapsing general-type case, smooth
local convergence was proved by Liu \cite{Liu}. 
In the collapsing case, Guo-Jian-Shi-Song \cite{GJSS} proved
uniform geometric bounds, and obtained Gromov-Hausdorff precompactness for these families of cscK metrics, and also conjectured that the GH limit should be the metric completion of the Song-Tian metric, which is homeomorphic to $B$.  
Recently, Fong-Liu \cite[Theorem 1.1]{FL} proved this conjecture of Guo-Jian-Shi-Song.  Note that we already know from \cite{Szek} that the metric completion of the Song-Tian metric is indeed homeomorphic to $B$. 

Uniform estimates in collapsing geometry have been studied
extensively for Calabi-Yau metrics and immortal
K\"ahler-Ricci flows.  Tosatti-Weinkove-Yang \cite{TWY} proved
local uniform convergence of the metrics and convergence of the
rescaled fiber metrics in both settings.  For higher order estimates,  the first breakthrough was due to Hein-Tosatti \cite{HT18} on collapsing Calabi-Yau metrics. They
proved uniform H\"older estimates away from the singular fibers
and estimates of all orders when the smooth fibers are pairwise
biholomorphic. Their later work \cite{HT21} removed this
restriction and established smooth local convergence, together
with an asymptotic expansion of the collapsing metrics.
For immortal K\"ahler-Ricci flows, Fong-Lee \cite{FongLee} obtained similar
higher-order estimates when the smooth fibers are pairwise
biholomorphic, while Chu-Lee \cite{ChuLee} proved uniform
H\"older estimates without this assumption. Hein-Lee-Tosatti
\cite{HLT} subsequently established estimates of all orders and
a uniform Ricci bound away from the singular fibers in the
general case.

For the collapsing cscK metrics, the local part of the Jian-Shi-Song
conjecture asks for smooth convergence away from the singular fibers.
Fong-Liu \cite[Theorem 1.1(1)]{FL} proved relative $C^0$ convergence
on every compact regular tube. In this paper, we prove smooth convergence
away from the singular fibers, thus settling the remaining part of
Jian-Shi-Song's conjecture in \cite{JSS}. 

\subsection{Main results}
For small $t>0$, write the cscK metric as
$$
 \omega_t=\chi+t\theta+dd^c\varphi_t,
$$
where $\chi=\pi^*\chi_B\in2\pi c_1(K_X)$ is projectively induced
and $\theta\in\gamma$ satisfies $\Ric(\theta)=-\chi$. We use the convention that $dd^c=\sqrt{-1}\partial\bar\partial$, and always normalize $\varphi_t$ by $
 \sup_X\varphi_t=0$. The scalar curvature of $\omega_t$ is denoted by $\Scal(\omega_t)=-\lambda_t$.

Let $\omega_B=\chi_B+dd^cf$ be the Song-Tian canonical metric on
$B^\circ$, where $f\in C^0(B)\cap C^\infty(B^\circ)$. We normalize $f$ by
$
 \int_X e^{\pi^*f}\theta^n=\int_X\theta^n,
$ and define the logarithmic volume
density $F_t$ by
$$
 F_t=\log\!\left(\frac{\omega_t^n}{\theta^n}
                   \frac{\int_X\theta^n}{\int_X\omega_t^n}\right).
$$
Note that this $F_t$ differs from that of \cite{GJSS} by a fixed constant.
For $b\in B^\circ$, let $\sigma_b\in\gamma|_{Y_b}$ be the
Ricci-flat metric on $Y_b=\pi^{-1}(b)$. These metrics vary smoothly with $b$ and give the relative Ricci-flat
form 
$$
\rho_0=\theta+dd^c\psi\quad \text{on}\ X^\circ,
$$
which restricts to
$\sigma_b$ on each such fiber.

Our reference is chosen to be the semi-Ricci-flat metric
$$
 \omega_t^0=\pi^*\omega_B+t\rho_0.
$$
It is K\"ahler on compact regular tubes for sufficiently small $t$.
The associated Riemannian metrics are denoted by $g_t$ and $g_t^0$ respectively. Note that we have 
$$
\omega_t=\omega_t^0+dd^c(\varphi_t-t\psi-\pi^* f).
$$

To state our main results, we first introduce some notations.
In a fixed smooth trivialization of a regular tube, set
$$
 [T]_t=(T_{BB},\ t^{-1/2}T_{BY},\ t^{-1}T_{YY})
$$
for a covariant two-tensor $T$. The norms $\|[T]_t\|_{C^k}$ are defined using ordinary
fixed derivatives of these blocks. They are uniformly equivalent under
changes of fixed smooth trivialization, see
Section \ref{sec:higher-orders} for details.\\

The first main theorem of this work is a higher order convergence result on regular tubes.

\begin{maintheorem}
\label{thm:intro-smooth}
As $t\downarrow0$, we have
$\|F_t-\pi^*f\|_{C^0(X)}\to0$, and
for every $K\subset\subset B^\circ$ and integer $k\ge0$, we have
$$
 \|[\omega_t-\omega_t^0]_t\|_{C^k(\pi^{-1}(K))}\longrightarrow0,
$$
and $F_t\longrightarrow\pi^*f
     \quad\text{in }C^\infty_{\rm loc}(X^\circ).$
In particular $\omega_t\to\pi^*\omega_B$ in
$C^\infty_{\rm loc}$ with respect to any fixed smooth background metric on $X^\circ$, and
$t^{-1}\omega_t|_{Y_b}\to\sigma_b$ smoothly. Moreover,
$$
 \|[\Ric(\omega_t)+\pi^*\omega_B]_t\|_{C^k(\pi^{-1}(K))}
       \longrightarrow0,
$$
and, for every $j\ge0$,
\begin{equation}\label{eq:intro-weighted}
 \sup_{\pi^{-1}(K)}t^{j/2}
 |(\nabla^{g_t^0})^j(\omega_t-\omega_t^0)|_{g_t^0}\longrightarrow0.
\end{equation}
\end{maintheorem}

According to the three weights we use, Theorem \ref{thm:intro-smooth} implies that, in fixed
smooth product coordinates, the horizontal, mixed, and vertical
components of $\omega_t-\omega_t^0$ are respectively $o(1)$,
$o(t^{1/2})$, and $o(t)$, together with all their derivatives in
the base and fiber variables.

Note that we require neither flat fibers nor holomorphic local triviality.
For regular fibers with finite torus covers, the method of Hein-Tosatti
\cite{HTtorus} could give stronger curvature estimates. See
Remark \ref{rem:flat-fiber-curvature} for an outline.

\medskip

We next study the asymptotic expansion of $\omega_t$. On a regular
tube, denote by $\Pi u$ the average of $u$ on $Y_b$ with respect
to $\sigma_b^r/r!$ and put $Qu=u-\pi^*(\Pi u)$. Write
$$
 b_t=\Pi(\varphi_t-t\psi),\qquad h_t=\chi_B+dd^cb_t.
$$
Theorem \ref{thm:intro-smooth} implies that $h_t\to\omega_B$
smoothly on compact subsets of $B^\circ$. Our second main theorem
describes the expansion of the metric relative to $\pi^*h_t$.
It allows singular fibers elsewhere.

\begin{maintheorem}\label{main:relative-expansion}
In the setting of Theorem \ref{thm:intro-smooth}, there are smooth
functions $u_j[h],z_j[h]$ with zero fiber average, depending on
the fiber and finitely many base derivatives of the
positive base metric $h$, such that for every $K\subset\subset B^\circ$
and all integers $N,k\ge0$, we have on $\pi^{-1}(K)$
\begin{equation}\label{eq:intro-relative}
 \omega_t=\pi^*h_t+t\rho_0+
       \sum_{j=0}^N t^{j+2}dd^cu_j[h_t]+O_{C^k}(t^{N+3}).
\end{equation}
More precisely,
$$
 \begin{aligned}
 Q(\varphi_t-t\psi)&=\sum_{j=0}^N t^{j+2}u_j[h_t]+O_{C^k}(t^{N+3}),\\
 QF_t&=\sum_{j=0}^N t^{j+2}z_j[h_t]+O_{C^k}(t^{N+3}).
 \end{aligned}
$$
The norms are taken with respect to a fixed smooth background
metric. The first coefficients are given in \eqref{eq:relative-leading}.
\end{maintheorem}

In particular, the first correction to $\pi^*h_t+t\rho_0$ is of
order $t^2$. The coefficients in Theorem \ref{main:relative-expansion}
still depend on $t$ through $h_t$. When the fibration is smooth
over the whole compact base, we can also determine the expansion of
$h_t$, and consequently, we can get the following expansion formula.

\begin{maintheorem}
\label{main:adiabatic}\label{thm:intro-submersion}\label{thm:smooth-submersion}
In the same setting as Theorem \ref{thm:intro-smooth}, suppose that $\pi:X\to B$ is a smooth submersion, with $B$ also smooth. Then there are
smooth closed real $(1,1)$-forms $\Xi_j$, independent of $t$,
such that, for every $N\ge1$ and $k\ge0$,
\begin{equation}\label{eq:expansion}
 \omega_t=\pi^*\omega_B+\sum_{j=1}^{N}t^j\Xi_j
                  +O_{C^k}(t^{N+1}),
\end{equation}
where the norms are taken with respect to a fixed smooth background
metric on $X$. 

The first coefficient has the form
$\Xi_1=\rho_0+\pi^*dd^cb_1$, where $b_1$ is the smooth function
on $B$ determined by \eqref{eq:smooth-base-correction}. In particular,
$
 [\Xi_1]=\gamma, \Xi_1|_{Y_b}=\sigma_b$, and $[\Xi_j]=0\ (j\ge2).$
Moreover, for every $k\ge0$,
$$
 F_t-\pi^*f=O_{C^k}(t^2),\qquad
 \Ric(\omega_t)+\pi^*\omega_B=O_{C^k}(t^2).
$$
\end{maintheorem}

The expansion in Theorem \ref{main:adiabatic} can also be obtained by an adiabatic construction,
following Fine \cite{Fine} and Dervan-Sektnan \cite{DS,DSosc}. See Remark \ref{rem:adiabatic} for more information.\\

\subsection{Methods of proof}\label{sec:intro-methods}

The higher-order estimates rest on a uniform weighted
\(W^{2,p}\) estimate and differentiation of the coupled cscK equations. Comparing with Hein-Tosatti's Schauder approach in \cite{HT18, HT21}, the \(W^{2,p}\) estimate is more flexible and convenient here. 
Our estimate controls second derivatives in the base, mixed, and
fiber directions with weights adapted to the collapsing scale.
Its constant is independent of \(t\), and all derivatives are taken
in the original base and fiber variables, see Theorem \ref{thm:scalar-cz}.

We first prove this estimate on a fixed product. This estimate is more or less standard.  Fiber averaging
separates functions constant along each fiber from functions with
zero fiber mean. The usual \(W^{2,p}\) estimate controls the first
part, while the fiber spectral gap controls the second. The
decomposition also appears in the work of Hein-Tosatti
\cite{HT18,HT21} and in Fine's adiabatic construction
\cite[Section~3.2]{Fine}. We then freeze the smooth reference
coefficients and use relative metric convergence to absorb the
remaining error terms. 

To obtain higher order derivatives' estimates, we differentiate along 
projectable vector fields. A vector field upstairs is called projectable if its pushforward is a well defined vector field downstairs. They preserve functions pulled back from the base, and their commutators with vertical vector fields remain vertical. Consequently, differentiating the fiberwise equations does not introduce horizontal derivatives multiplied by the large collapsing factor \(t^{-1}\). This keeps the commutator terms compatible with the weighted \(W^{2,p}\) estimate and allows us to obtain higher-order bounds uniformly as the fibers collapse. Note that the use of projectible vector fields also appears in Hein-Tosatti \cite[Lemma 2.2]{HT21}.
Once these derivative bounds are established, the
boundedness-implies-convergence principle of Jian-Shi
\cite[Theorem~1.1]{JS} upgrades the known zeroth-order convergence
to smooth convergence. 

For the asymptotic expansion, let $Q$ be the operator subtracting the average on each
fiber with respect to its Ricci-flat volume form. We apply
Theorem \ref{thm:intro-smooth} twice. The convergence of the rescaled
fiber metrics and the corresponding convergence of the Ricci forms
give, respectively,
$$
 t^{-1}Q(\varphi_t-t\psi)\longrightarrow0,\qquad
 t^{-1}QF_t\longrightarrow0
$$
smoothly on compact regular tubes, by solving a Poisson equation on
each fiber. With this choice of unknowns the two projected equations
extend smoothly to $t=0$. Their linearization consists of two copies
of the fiber Laplacian. Keeping the actual base form $h_t$ fixed in
the coefficient calculation, we get the local expansion.

For a smooth fibration over a compact base, we include the two
averaged equations in the same calculation. At each order we now
solve, in addition, an equation with $\Delta_B-1$ for the averaged
density and a Poisson equation for the base potential. The first
averaged equations show that the linear term in $F_t-\pi^*f$ vanishes.
In both cases we expand the equations and use the higher order
estimates to bound the remainders.\\

Finally, we would like to remark that many of the arguments here in fact work also for more
general collapsing problems in K\"ahler geometry, including collapsing Calabi-Yau metrics and immortal K\"ahler-Ricci flow. Since these results are already available in the literature, we do not write down the details here to make the paper shorter.\\ 

In Section \ref{sec:csck-local}, we  recall the known lower order estimates and
prove the global uniform convergence of the potentials and densities.
Using the local $C^0$ convergence of metrics,  we develop the weighted $W^{2,p}$ estimate in Section \ref{sec:higher-orders} , and prove the higher order estimates of
Theorem \ref{thm:intro-smooth} by differentiating the equations by projectible vector fields and using the weighted estimate.
Finally,  in Section \ref{sec:further-csck} , we prove Theorem \ref{main:relative-expansion},  the local expansion relative
to $h_t$,  and then the full expansion in Theorem \ref{main:adiabatic}
for smooth fibrations.\\

\noindent{\bf Acknowledgement:} We would like to thank Professor Jian Song for sharing his ideas and for helpful discussions. We also thank Professor Bin Guo for his collaboration in a previous work, which is the starting point of the project here.  Wangjian Jian is supported in part by NSFC grants 12371058, 12422103,
12201610 and 12288201; BJNSF grant JR25002; and National Key
R\&D Program of China grants 2023YFA1009900 and 2021YFA1003100. Yalong Shi is supported in part by NSFC grant 12371058.\\

\noindent{\bf Declaration of AI usage:}  We start the project when we use ChatGPT to find simplifications of the work of Hein-Tosatti on collapsing Calabi-Yau metrics.  ChatGPT suggested the weighted semi-norm in Section \ref{sec:higher-orders} and the idea of expanding via subtracting fiber averages. We recogonized the relavance of these methods to our cscK problem and used
ChatGPT  to develop proof strategies and to generate drafts of proofs.  The authors take full responsibility for the correctness of mathematical results, references, and final presentation.

\section{Global uniform convergence of $\varphi_t$ and $F_t$}
\label{sec:csck-local}

Let $X^n$ be a compact connected K\"ahler manifold with semiample canonical
bundle. Let $\pi:X\to B$ be the Iitaka fibration, where $B$ is normal and projective
and all the fibers are connected. Write
$$
 0<m=\dim B<n,\qquad r=n-m,\qquad B^\circ=B\setminus\Sigma,
 \qquad X^\circ=\pi^{-1}(B^\circ),
$$
where $\Sigma$ is the discriminant locus, including the singular locus
of $B$, so that $B^\circ$ is smooth and $\pi$ is a submersion over it.
Fix a K\"ahler class $\gamma$, a projectively induced form
$\chi=\pi^*\chi_B\in2\pi c_1(K_X)$, and
$\theta\in\gamma$ with $\Ric(\theta)=-\chi$, as supplied by
Yau's theorem \cite{Yau}. 
For all sufficiently small $t>0$, the existence theorem of
Jian-Shi-Song \cite{JSS} supplies the cscK metric
\begin{equation}\label{loc:eq:family}
 \omega_t=\alpha_t+dd^c\varphi_t,
\end{equation}
where $\alpha_t=\chi+t\theta$ and $\varphi_t$ is normalized by $\sup_X\varphi_t=0$. The scalar curvature of $\omega_t$ is denoted by $\Scal(\omega_t)=-\lambda_t$. Put
$$
 V_\theta=\int_X\frac{\theta^n}{n!},\qquad
 V_t=\int_X\frac{\alpha_t^n}{n!},\qquad V_B=\int_B\frac{\chi_B^m}{m!},\qquad
 c_t=\frac{V_t}{V_\theta}.
$$
We normalize the logarithmic of volume density $F_t$ by
\begin{equation}\label{eq:density}
 \omega_t^n=c_te^{F_t}\theta^n.
\end{equation}
The Song-Tian metric on $B$ is constructed in \cite{ST}. It is defined by $\omega_B=\chi_B+dd^cf$
as current, where $f\in C^0(B)\cap C^\infty(B^\circ)$ satisfying
\begin{equation}\label{loc:eq:canonical}
 \frac{\omega_B^m}{m!}
   =\frac{V_B}{V_\theta}e^f\pi_*\!\left(\frac{\theta^n}{n!}\right).
\end{equation}
On $B^\circ$, $\omega_B$ is a smooth metric, satisfying
$$\Ric(\omega_B)=-\omega_B+\omega_{\rm WP}.$$
We next choose the reference metrics on tubes of regular fibers. Let $\sigma_b\in[\theta|_{Y_b}]$ be the unique Ricci-flat metric on
$Y_b=\pi^{-1}(b)$. Since the fiberwise normalized solution of the
Ricci-flat equation depends smoothly on $b$, we can get a smooth function $\psi$ on $X^\circ$ such that $\int_{Y_b}\psi\,\theta^r=0$, and the form
$$
 \rho_0=\theta+dd^c\psi
$$
 on $X^\circ$ satisfies
$\rho_0|_{Y_b}=\sigma_b$. It is called semi Ricci-flat form in \cite{TWY}.
The form
\begin{equation}\label{loc:eq:reference}
 \omega_t^0=\pi^*\omega_B+t\rho_0
\end{equation}
is positive on every compact regular tube for small $t$. We shall call it the semi-Ricci-flat metric following \cite{HT18}.

We have the following equations:
\begin{equation}\label{loc:eq:scalar}
\Ric(\omega_t)=-\chi-dd^cF_t,\qquad
 \Delta_{\omega_t}F_t=\lambda_t-\tr_{\omega_t}\chi,
\end{equation}
and
\begin{equation}\label{loc:eq:potential}
 \Delta_{\omega_t}\varphi_t=n-\tr_{\omega_t}\chi-t\tr_{\omega_t}\theta.
\end{equation}
The volume and the scalar curvature have the following dependence on $t$:
\begin{equation}\label{loc:eq:volume-polynomial}
 \begin{gathered}
 V_t=t^r\sum_{j=0}^mv_jt^j,\qquad
 v_j:=\int_X\frac{\chi^{m-j}\wedge\theta^{r+j}}{(m-j)!(r+j)!},\\ 
 \lambda_t=n-t\frac{V_t'}{V_t}=m+O(t),\qquad 0<\lambda_t\le m.
 \end{gathered}
\end{equation}

The initial estimate of Guo-Jian-Shi-Song
\cite[Theorem 2.1]{GJSS}, with $F_t$ as in \eqref{eq:density}, is
\begin{equation}\label{loc:eq:initial}
 \norm{\varphi_t}_\infty+\norm{F_t}_\infty\le C.
\end{equation}

Since our original proof of lower order estimates has substantial overlap with the work of
Fong-Liu \cite{FL}, we use their results to simplify the exposition.
The following proposition collects their Lemmas 3.2, 3.3, 4.2, 4.4, 4.7 and 6.7.

\begin{proposition}[Fong-Liu \cite{FL}]\label{loc:prop:fong-liu}
The family $\omega_t$ in \eqref{loc:eq:family} has the following properties.
\begin{enumerate}
\item There is a constant $C$, independent of $t$, such that
$$
 \tr_{\omega_t}\chi+|\partial F_t|_{\omega_t}^2\le C.
$$
\item As $t\downarrow0$,
$$
 F_t\longrightarrow\pi^*f\quad\text{in }L^p(X,\theta^n/n!)
 \qquad(1\le p<\infty).
$$
Every subsequential $L^1(X,\theta^n/n!)$ limit of $\varphi_t$ has the
form $\pi^*v$, where $v$ is a bounded $\chi_B$-psh function
satisfying
$$
 \frac{(\chi_B+dd^cv)^m}{m!}
 =\frac{V_B}{V_\theta}e^f\pi_*\!\left(\frac{\theta^n}{n!}\right).
$$
\item For every $K\subset\subset B^\circ$,
\begin{equation}\label{loc:eq:relative-limit}
 \norm{\omega_t-\omega_t^0}_{C^0(\pi^{-1}(K),\omega_t^0)}
       \longrightarrow0.
\end{equation}
\end{enumerate}
\end{proposition}

Note that their reference metric
$\pi^*\omega_B+t\theta$ is uniformly equivalent to the metric $\omega_t^0$ in \eqref{loc:eq:reference} on every compact regular tube. Thus either reference metric defines an equivalent norm for the tensor difference in \eqref{loc:eq:relative-limit}.

Now we prove uniform convergence of $\varphi_t$ and $F_t$ on all of $X$, including the singular fibers. Note that the higher order estimates below use only the local convergence in Proposition \ref{loc:prop:fong-liu}.

\begin{proposition}\label{loc:prop:global-convergence}
As $t\downarrow0$, we have
\begin{equation}\label{loc:eq:canonical-limit}
 \norm{\varphi_t-(\pi^*f-\sup_Bf)}_{C^0(X)}\longrightarrow0,
 \qquad \norm{F_t-\pi^*f}_{C^0(X)}\longrightarrow0.
\end{equation}
\end{proposition}

\begin{proof}
Put 
$a_t=\varphi_t-(\pi^*f-\sup_B f)$ and $d_t=F_t-\pi^*f$. 
Proposition \ref{loc:prop:fong-liu} gives us $d_t\to0$ in $L^1(X,\theta^n/n!)$.

We first prove that $a_t\to0$ in $L^1(X,\theta^n/n!)$ and that
$\limsup_{t\to0}\sup_X a_t\le0$. 

Since $\sup_X\varphi_t=0$ and
$dd^c\varphi_t\ge-\chi-\theta$ for $t\le1$, the potentials $\varphi_t$ are
precompact in $L^1$. By Proposition \ref{loc:prop:fong-liu}, each
subsequential limit of $\varphi_t$ is of the form $\pi^*v$, where $v$ is bounded and has the
same Monge-Ampère measure as $f$. On a projective resolution of
$B$, the pullback class is big and semipositive. Since bounded
potentials have full mass and finite energy there, the uniqueness result
\cite[Theorem 4.7]{BBGZ} gives us $v=f+c$.

Since the limit $\pi^*f+c$ is continuous and nonpositive, we can apply Hartogs' lemma
\cite[Theorem 1.46]{GZ} on finitely many coordinate balls
after adding fixed local potentials. This gives us
$$
 \limsup_j\sup_X(\varphi_{t_j}-\pi^*f-c)\le0
$$
along the convergent subsequence. Since $\sup_X\varphi_{t_j}=0$,
the limit $\pi^*f+c$ must have supremum zero, so $c=-\sup_B f$. This argument applies
to every sequence $t_j\to0$ and hence proves both assertions about $a_t$.

To obtain the remaining bounds we use the following heat kernel estimate of
Guo-Phong-Song-Sturm \cite[Theorems 2.1 and 2.2]{GPSS}:
If a family of K\"ahler metrics on the fixed $(X,\theta)$ satisfies
$$
 C^{-1}\le
 \frac{V_\theta}{\int_X\omega^n/n!}\frac{\omega^n}{\theta^n}
 \le C,\qquad [\omega]\cdot[\theta]^{n-1}\le C,
$$
then, for each $s>0$, there is a uniform constant $C_s$ such that
$$
 \|e^{s\Delta_\omega}h\|_\infty
 \le\frac{C_s}{\int_X\omega^n/n!}
       \int_X|h|\,\frac{\omega^n}{n!}.
$$
In particular, for a continuous weak subsolution $\Delta_\omega h\ge-A$, we have
$$
 e^{s\Delta_\omega}h-h
 =\int_0^s e^{a\Delta_\omega}\Delta_\omega h\,da\ge-As.
$$
Applying the heat equation estimate above, we get
\begin{equation}\label{loc:eq:heat}
 \sup_Xh\le\frac{C_s}{\int_X\omega^n/n!}
               \int_X|h|\,\frac{\omega^n}{n!}+As.
\end{equation}

In our case, the hypotheses of \cite{GPSS} hold for $\omega_t$ by
\eqref{eq:density}, \eqref{loc:eq:initial}, and the boundedness of
$[\alpha_t]\cdot[\theta]^{n-1}$. Consequently, if a family of continuous functions $h_t$ satisfies $\Delta_{\omega_t} h_t \geq -A$ in the weak sense for a uniform constant $A>0$ and 
$V_t^{-1}\int_X|h_t|\,\omega_t^n/n!\to0$, then $\limsup\sup_Xh_t\le0$: we can first fix $s$ and let
$t\to0$ in \eqref{loc:eq:heat}, and then let $s\downarrow0$.

We now apply this argument to the two functions
$$
 Q_t^+=d_t-a_t=F_t-\varphi_t-\sup_B f,\qquad
 Q_t^-=-d_t-a_t=-F_t-\varphi_t+2\pi^*f-\sup_B f.
$$
Both $Q_t^{\pm}$ converge to zero in $L^1(X,\theta^n/n!)$. This is enough for
the heat equation estimate: by \eqref{eq:density} and \eqref{loc:eq:initial},
$$
 \frac1{V_t}\int_X|Q_t^\pm|\,\frac{\omega_t^n}{n!}
 =\frac1{V_\theta}\int_X|Q_t^\pm|e^{F_t}\,\frac{\theta^n}{n!}
 \longrightarrow0.
$$
By \eqref{loc:eq:scalar} and
\eqref{loc:eq:potential}, direct computation gives us
$$
 \begin{aligned}
 \Delta_{\omega_t}Q_t^+
    &=\lambda_t-n+t\tr_{\omega_t}\theta\ge-n,\\
 \Delta_{\omega_t}Q_t^-
    &=-\lambda_t-n+t\tr_{\omega_t}\theta
       +2\tr_{\omega_t}(\chi+dd^c\pi^*f)\ge-(m+n).
 \end{aligned}
$$
The second bound holds weakly across the singular fibers because
$\chi+dd^c\pi^*f$ is a positive current. Apply the heat equation estimate, we get
$\limsup_{t\to0}\sup_X Q_t^\pm\le0$.

Now for any given $\epsilon>0$, when $t$ is small, we have $Q_t^\pm\le\epsilon$. On the other hand, the Hartogs bound gives us $a_t\le \epsilon$ for $t$ small enough. These imply  $|a_t|\le\epsilon$ and $|d_t|\le2\epsilon$ on $X$, which finish the proof of \eqref{loc:eq:canonical-limit}.
\end{proof}

\section{Higher-order estimates on regular tubes}\label{sec:higher-orders}\label{sec:normalization}

In this section, we prove the higher order estimates of Theorem \ref{thm:intro-smooth}. We shall first develop a weighted $W^{2,p}$
estimate for the scalar Laplacian.  Then we apply it to successive derivatives of the volume
and scalar curvature equations to obtain higher order estimates.

To begin, let $D\subset\subset B^\circ$ be a coordinate ball on $B^\circ$. After shrinking
$D$,  we can choose a smooth trivialization $\pi^{-1}(D)\simeq D\times Y$, with
$Y$ compact and connected. Write $D_B$ and $D_Y$ for ordinary
derivatives in base and fiber coordinates, respectively.
For covariant derivatives along the fibers we use the connection
$\nabla_Y$ of a fixed smooth metric on $Y$.
Unless otherwise specified, all $L^p$ norms are
taken with respect to a fixed smooth product volume form.

Although this is generally not a holomorphic product, the complex
structure $J$ is smooth and $d\pi$ is complex linear. Consequently, with
respect to the splitting
$T(D\times Y)=TD\oplus TY$, $J$ must be of the form
$$
 J=\begin{pmatrix}J_B&0\\ A&J_Y\end{pmatrix},
$$
where $J_B$ is the constant standard complex structure on $D$, while $A,J_Y$ vary smoothly. In particular $J$ maps vertical vectors
to vertical vectors. 

For a covariant two-tensor $T$, write $BB,BY,YY$ for its
horizontal, mixed, and vertical components. We write
\begin{equation}\label{eq:normalized-blocks}
 [T]_t=(T_{BB},\ t^{-1/2}T_{BY},\ t^{-1}T_{YY}).
\end{equation}
These weights arise from the frame
$(\partial_x,t^{-1/2}\partial_y)$, whose lengths with respect to the reference
metric are uniformly bounded, both from above and from below.  Evaluating $T$ on
two horizontal vectors, one horizontal and one normalized vertical
vector, or two normalized vertical vectors gives precisely the three
blocks in \eqref{eq:normalized-blocks}.  We define
$\|[T]_t\|_{W^{k,p}}$ and $\|[T]_t\|_{C^k}$ by taking ordinary
derivatives of these components up to order $k$. We also write $|T|_t=|[T]_t|$
for the corresponding pointwise norm, which is uniformly equivalent
to $|T|_{\omega_t^0}$.

These definitions are stable under a change of smooth
trivializations preserving the base projection. In fact, the horizontal lifts
will then change by bounded vertical vector fields: if
$X'=X+C^\alpha Y_\alpha$, then
$$
 X'=X+\sqrt t\,C^\alpha(t^{-1/2}Y_\alpha).
$$
The change in the normalized frame and its inverse thus have
bounded coefficients with bounded derivatives. In particular
the norms are uniformly equivalent under such changes of trivialization.

\subsection{A uniform weighted $W^{2,p}$ estimate}
\label{sec:scalar-cz}

For $1<p<\infty$, we introduce the semi-norm
$$
 \mathcal H_{t,p}(u;D)
 =\|D_B^2u\|_{L^p(D\times Y)}
  +t^{-1/2}\|D_B\nabla_Yu\|_{L^p(D\times Y)}
  +t^{-1}\bigl(\|\nabla_Y^2u\|_{L^p(D\times Y)}
                         +\|\nabla_Yu\|_{L^p(D\times Y)}\bigr).
$$

To motivate the definition of $\mathcal H_{t,p}(u;D)$ and for later use, we now compute the complex Hessian of a function in smooth product coordinates. Write $q=(x,y)$ for real product coordinates and
$J_A^{\ C}$ for the components of $J\partial_{q^A}$.
Differentiating $2(d^cu)_A=-J_A^{\ C}\partial_Cu$ gives
\begin{equation}\label{eq:ddc-coordinates}
 2(dd^cu)_{AB}
 =J_A^{\ C}\partial_B\partial_Cu
  -J_B^{\ C}\partial_A\partial_Cu
  +(\partial_BJ_A^{\ C}-\partial_AJ_B^{\ C})\partial_Cu.
\end{equation}
Observe that when $C$ is a base index, $J_A^{\ C}$ is always a constant: it is a coefficient
of $J_B$ for a horizontal input, and is zero for a vertical input.
Thus the first-order terms in \eqref{eq:ddc-coordinates} involve
only vertical derivatives of $u$. For example, use indices
$i,j$ for the base and $\alpha,\gamma$ for the fiber. The mixed
component is
$$
 \begin{aligned}
 2(dd^cu)_{i\alpha}
 ={}&(J_B)_i^{\ j}\partial_\alpha\partial_j u
       +A_i^{\ \gamma}\partial_\alpha\partial_\gamma u
       -(J_Y)_\alpha^{\ \gamma}\partial_i\partial_\gamma u\\
 &+\bigl(\partial_\alpha A_i^{\ \gamma}
       -\partial_i(J_Y)_\alpha^{\ \gamma}\bigr)\partial_\gamma u.
 \end{aligned}
$$
Using $B,Y$ to denote the corresponding blocks, we find
$$
 \begin{aligned}
 |(dd^cu)_{BB}|&\le C\bigl(|D_B^2u|+|D_BD_Yu|+|D_Yu|\bigr),\\
 |(dd^cu)_{BY}|&\le C\bigl(|D_BD_Yu|+|D_Y^2u|+|D_Yu|\bigr),\\
 |(dd^cu)_{YY}|&\le C\bigl(|D_Y^2u|+|D_Yu|\bigr).
 \end{aligned}
$$
Let
$\widehat\omega_t=\pi^*\beta+t\rho_0$, where $\beta$ is any fixed
smooth K\"ahler form on the base. Note that choosing $\beta=\omega_B$ gives us
$\omega_t^0$. On a compact regular tube, the metric $\widehat\omega_t$ is uniformly
equivalent to $g_\beta\oplus t g_Y$. Consequently the preceding bounds give us
\begin{equation}\label{eq:ddc-bound}
 |dd^cu|_{\widehat\omega_t}\le C\bigl(|D_B^2u|
             +t^{-1/2}|D_B\nabla_Yu|+t^{-1}|\nabla_Y^2u|+t^{-1}|\nabla_Yu|\bigr).
\end{equation}
Integrating \eqref{eq:ddc-bound} gives us $\big\|\,|dd^cu|_{\widehat\omega_t}\big\|_{L^p}\le C\Htp(u)$.
This explains both the weights and the extra vertical first order derivative term in the norm. It also explains why changing fiber complex structures does not require a new kind of derivative on the right.\\

We start with the following lemma in the product case, which is the model of the weighted $W^{2,p}$ estimate.

\begin{lemma}\label{lem:product-cz}
Let $(Y,g_Y)$ be a closed, connected, oriented Riemannian manifold. On
$\mathbb R^d\times Y$ put
$L_t=\Delta_{\mathbb R^d}+t^{-1}\Delta_Y$. Then for every $1<p<\infty$, we have
$$
 \mathcal H_{t,p}(u;\mathbb R^d)
             \le C_p\|L_tu\|_{L^p(\mathbb R^d\times Y)}
 \qquad (u\in C_c^\infty(\mathbb R^d\times Y)),
$$
where $C_p$ is a constant independent of $0<t\le1$.
\end{lemma}
\begin{proof}
First observe that if we rescale the base by setting $v(\xi,y)=u(\sqrt t\,\xi,y)$, then a direct computation shows that
$$
 \begin{gathered}
 L_1v(\xi,y)=t(L_tu)(\sqrt t\,\xi,y),\\
 \mathcal H_{t,p}(u)=t^{d/(2p)-1}\mathcal H_{1,p}(v),
 \qquad
 \|L_tu\|_p=t^{d/(2p)-1}\|L_1v\|_p.
 \end{gathered}
$$
Thus it suffices to prove the estimate
for $t=1$. We rename $v$ as $u$ and write
$M=\mathbb R^d\times Y$.

We define the fiber average
$$
 Pu(x)=\frac1{\Vol(Y,g_Y)}\int_Yu(x,y)\,dV_{g_Y}(y),
$$
and define $Qu=u-Pu$, where we identify $Pu$ (as a function on $\mathbb R^d$) with its pullback on $M$.
Note that both operators $P$ and $Q$ commute with $L_1$.
Since $Pu$ depends only on the base, by the Euclidean
$W^{2,p}$ estimate we have 
$$
 \|D_B^2Pu\|_p
 \le C_p\|\Delta_{\mathbb R^d}Pu\|_p
 =C_p\|P(L_1u)\|_p\le C_p\|L_1u\|_p.
$$

For the fiber-mean-zero part $Qu$, let $\lambda_1>0$ be the first
positive eigenvalue of $-\Delta_Y$. The fiber heat operator
$T_s=e^{s\Delta_Y}Q$ has $L^2$ operator norm at most
$e^{-\lambda_1s}$ and has operator norm at most $2$ on both
$L^1$ and $L^\infty$. Interpolating the $L^2$ bound
with the appropriate endpoint gives us
$$
 \|T_s\|_{L^p\to L^p}\le 2^{1-\vartheta_p}e^{-\vartheta_p\lambda_1s},
 \qquad \vartheta_p=2\min\{1/p,1-1/p\}>0.
$$
The base heat operator is a contraction, so the same decay estimate holds
for $e^{sL_1}$ on functions with zero fiber-mean. In particular
$e^{sL_1}Qu\to0$ in $L^p$. Consequently, $Qu=-\int_0^\infty e^{sL_1}L_1Qu\,ds$, and we have
$$
 \|Qu\|_p\le C_p\|L_1 Qu\|_p\le C_p\|L_1u\|_p.
$$

Finally, ordinary elliptic estimate on the product gives us
$$
 \|Qu\|_{W^{2,p}(M)}
 \le C_p\bigl(\|L_1 Qu\|_p+\|Qu\|_p\bigr)
 \le C_p\|L_1u\|_p.
$$
This controls all second derivatives of $Qu$ and its vertical first order derivatives.
Together with the estimate for $Pu$, it proves the lemma.
\end{proof}

We next prove the weighted $W^{2,p}$ for our cscK family. The idea is to reduce the estimate to the product case in Lemma \ref{lem:product-cz}. There are two difficulties. First,
the complex structure of the fiber and the fiber Calabi-Yau metric may vary with the base
point. Second, we only have relative $C^0$ convergence of the
metrics, without any uniform control for their derivatives.
We shall see that both difficulties can be handled by a perturbation argument.

\begin{theorem}[Weighted $W^{2,p}$ interior estimate]\label{thm:scalar-cz}
Let $\omega_t$ be the family of cscK metrics in Section
\ref{sec:csck-local}. For every $1<p<\infty$ and
$D'\subset\subset D\subset\subset B^\circ$, there exists a
constant $C=C(p,D',D)$, independent of $t$, such that
$$
 \mathcal H_{t,p}(u;D')
 \le C\left(
 \|\Delta_{\omega_t}u\|_{L^p(D\times Y)}
 +\|u\|_{L^p(D\times Y)}\right)
$$
for every smooth real-valued function $u$ on $\pi^{-1}(D)$ and all
sufficiently small $t>0$.
\end{theorem}

\begin{proof}
Fix $1<p<\infty$. We start with functions supported on a compact tube and then use cutoff functions to obtain the interior estimate.

\medskip
\noindent\emph{Step 1. Comparison with a fixed product.}

Let $B_R=B_R(b_0)\subset\subset D$ be a coordinate ball. We freeze the base and fiber
forms at $b_0$ and use the product complex structure
$$
 \Omega_t=\omega_B(b_0)\oplus t\sigma_{b_0},
 \qquad
 J_0=J_B\oplus J_Y(b_0,\cdot).
$$
Here the trivialization identifies $Y_{b_0}$ with $Y$, $\omega_B(b_0)$ is regarded as a constant coefficient
K\"ahler metric on the base coordinate ball, and $\sigma_{b_0}$
is regarded as a fixed Ricci-flat metric on $Y$. Denote the
corresponding Laplacian by
$$
 L_t^0=\Delta_{\omega_B(b_0)}+t^{-1}\Delta_{\sigma_{b_0}}.
$$
Applying Lemma \ref{lem:product-cz}, we have
\begin{equation}\label{eq:frozen-product-estimate}
\Htp(v)\le C_p\|L_t^0v\|_p,\qquad \forall v\in C_c^\infty(B_R\times Y).
\end{equation} 
Here we may use
covariant derivatives with respect to $\sigma_{b_0}$ for vertical derivatives,
since changing the fiber connection gives an equivalent
weighted semi-norm.

We now compare $\Delta_{\omega_t}$ with $L_t^0$. To distinguish
the two complex structures, we write
$$
 d_J^cv=-\frac12dv\circ J,\qquad
 d_{J_0}^cv=-\frac12dv\circ J_0.
$$
For any real two-form $T$, not necessarily of type $(1,1)$, we can define its trace by
$$
 \tr_\omega T=\frac{nT\wedge\omega^{n-1}}{\omega^n}.
$$
Thus we have
\begin{equation}\label{eq:laplacian-comparison}
 (\Delta_{\omega_t}-L_t^0)v
 =(\tr_{\omega_t}-\tr_{\Omega_t})dd_J^cv+\tr_{\Omega_t}(dd_J^cv-dd_{J_0}^cv).
\end{equation}
The first term comes from the change of K\"ahler forms, while the second comes from the change of complex structures.

We first estimate the term from change of K\"ahler forms. By Proposition
\ref{loc:prop:fong-liu}, we have
$$
 \varepsilon_t:=
 \|\omega_t-\omega_t^0\|_{C^0(\pi^{-1}(D),\omega_t^0)}
 \longrightarrow0,
$$
where $\omega_t^0=\pi^*\omega_B+t\rho_0$. On the other hand, with respect to the
normalized frame $(\partial_x,t^{-1/2}\partial_y),$
the horizontal, mixed and vertical components of
$\omega_t^0-\Omega_t$ are respectively
$$
 O(R+t),\qquad O(\sqrt t),\qquad O(R).
$$
Indeed, the variation of the base and fiber metrics over
$B_R$ is of order $R$, while the mixed components of
$t\rho_0$ are of order $\sqrt t$ in the normalized frame.
It follows that
$$
 |\omega_t-\Omega_t|_t
 \le C(R+\sqrt t+\varepsilon_t).
$$
Since both forms are uniformly nondegenerate in this frame,
the formula for the trace gives
$$
 |(\tr_{\omega_t}-\tr_{\Omega_t})T|
 \le C(R+\sqrt t+\varepsilon_t)|T|_t.
$$
Applying this to the real 2-form $T=dd_J^cv$ and using
\eqref{eq:ddc-bound}, we obtain
$$
 \|(\tr_{\omega_t}-\tr_{\Omega_t})dd_J^cv\|_{L^p}
 \le C(R+\sqrt t+\varepsilon_t)
                \mathcal H_{t,p}(v;B_R).
$$
Note that no derivative of $\omega_t$ is involved in this
estimate.

We next estimate the term from change of complex structures. Put
$$
 K=J-J_0
 =\begin{pmatrix}
 0&0\\
 A&J_Y(b,y)-J_Y(b_0,y)
 \end{pmatrix}.
$$
Observe that $K$ takes values
in the vertical tangent bundle. Since
$$
 dd_J^cv-dd_{J_0}^cv=-\frac12d(dv\circ K),
$$
this implies that only vertical first order
derivatives of $v$ occur when the derivative falls on $K$. In particular, the horizontal components satisfy
$$
 |(dd_J^cv-dd_{J_0}^cv)_{BB}|
 \le C\bigl(|D_B\nabla_Yv|+|\nabla_Yv|\bigr).
$$

On the other hand, the restriction of $K$ to
the vertical tangent bundle, together with all its fiber
derivatives, is of order $R$. This implies
$$
 |(dd_J^cv-dd_{J_0}^cv)_{YY}|
 \le CR\bigl(|\nabla_Y^2v|+|\nabla_Yv|\bigr).
$$
Since $\Omega_t$ is a product metric, its trace involves
only the horizontal and vertical components. Therefore
$$
 |\tr_{\Omega_t}(dd_J^cv-dd_{J_0}^cv)|\le C\bigl(|D_B\nabla_Yv|+|\nabla_Yv|\bigr)
       +CRt^{-1}\bigl(|\nabla_Y^2v|+|\nabla_Yv|\bigr).
$$
By the definition of the weighted semi-norm, we conclude that
$$
 \|\tr_{\Omega_t}(dd_J^cv-dd_{J_0}^cv)\|_{L^p}
 \le C(R+\sqrt t)\mathcal H_{t,p}(v;B_R).
$$

Combining these two estimates with
\eqref{eq:laplacian-comparison}, we obtain
$$
 \|(\Delta_{\omega_t}-L_t^0)v\|_{L^p}
 \le C(R+\sqrt t+\varepsilon_t)
                  \mathcal H_{t,p}(v;B_R).
$$
Consequently, \eqref{eq:frozen-product-estimate} implies
$$\mathcal H_{t,p}(v;B_R)
 \le C_p\|\Delta_{\omega_t}v\|_{L^p}+C_pC(R+\sqrt t+\varepsilon_t)
                       \mathcal H_{t,p}(v;B_R).
$$
Choosing $R$ sufficiently small, then when $t$ is
small enough, we can absorb the last term into the left hand side.
This proves
\begin{equation}\label{eq:compact-support-weighted}
 \mathcal H_{t,p}(v;B_R)
 \le C_p\|\Delta_{\omega_t}v\|_{L^p(B_R\times Y)}
\end{equation}
for every $v\in C_c^\infty(B_R\times Y)$, with a constant
independent of $t$.

\medskip
\noindent\emph{Step 2. The interior estimate.}

We now remove the compact support assumption by using cutoff
functions on the base. For simplicity, write
$$
 H(s)=\mathcal H_{t,p}(u;B_s),\qquad G(s)=\|D_Bu\|_{L^p(B_s\times Y)}
       +t^{-1/2}\|\nabla_Yu\|_{L^p(B_s\times Y)}.
$$
For $R/2\le r<s<R$, choose a smooth cutoff function $\zeta$
on the base, supported in $B_s$ and equal to one on $B_r$,
such that
$$
 |D_B\zeta|\le\frac{C}{s-r},\qquad
 |D_B^2\zeta|\le\frac{C}{(s-r)^2}.
$$
We regard $\zeta$ as a function on the total space by
pullback. Applying \eqref{eq:compact-support-weighted} to
$v=\zeta u$ and using
$$
 \Delta_{\omega_t}(\zeta u)
 =\zeta\Delta_{\omega_t}u+u\Delta_{\omega_t}\zeta
   +2\operatorname{Re}
          \langle\partial\zeta,\partial u\rangle_{\omega_t},
$$
we obtain
\begin{equation}\label{eq:weighted-cutoff}
 H(r)\le C\left(
 \|\Delta_{\omega_t}u\|_{L^p(B_R\times Y)}+\frac{G(s)}{s-r}+\frac{\|u\|_{L^p(B_R\times Y)}}{(s-r)^2}\right).
\end{equation}
Here we used the fact that $\zeta$ depends only on the
base variables and that by the uniform equivalence of $\omega_t$
and $\omega_t^0$, we have
$$
 \begin{aligned}
 |\Delta_{\omega_t}\zeta|
 &\le \frac{C}{(s-r)^2},\\
 |\langle\partial\zeta,\partial u\rangle_{\omega_t}|
 &\le\frac{C}{s-r}
      \bigl(|D_Bu|+t^{-1/2}|\nabla_Yu|\bigr).
 \end{aligned}
$$

We claim that the following interpolation inequality holds
uniformly in $t$:
\begin{equation}\label{eq:weighted-interpolation}
 G(s)\le\eta H(s)+C_R\eta^{-1}\|u\|_{L^p(B_R\times Y)},
 \qquad 0<\eta\le\min\{1,R\}.
\end{equation}
For the horizontal derivatives, this follows from the
ordinary interpolation inequality on the base balls $B_s$,
whose radii lie between $R/2$ and $R$.

For the vertical derivatives, we can subtract the average of $u$
with respect to the fixed fiber metric on each fiber.
The usual interpolation inequality and the Poincar\'e
inequality on the compact fiber imply
$$
 \|\nabla_Yu\|_{L^p(Y)}
 \le C\|u\|_{L^p(Y)}^{1/2}
       \|\nabla_Y^2u\|_{L^p(Y)}^{1/2}.
$$
Integrating over the base and applying H\"older's inequality,
we obtain
$$
 \|\nabla_Yu\|_{L^p(B_s\times Y)}
 \le C\|u\|_{L^p(B_s\times Y)}^{1/2}
       \|\nabla_Y^2u\|_{L^p(B_s\times Y)}^{1/2}.
$$
Multiplying by $t^{-1/2}$ and using Young's inequality gives us
$$
 t^{-1/2}\|\nabla_Yu\|_{L^p(B_s\times Y)}
 \le \eta t^{-1}\|\nabla_Y^2u\|_{L^p(B_s\times Y)}
       +C\eta^{-1}\|u\|_{L^p(B_R\times Y)}.
$$
This proves \eqref{eq:weighted-interpolation}.

Substituting \eqref{eq:weighted-interpolation} into
\eqref{eq:weighted-cutoff} and choosing $\eta$ to be a
sufficiently small multiple of $s-r$, we obtain
$$
 H(r)\le\frac18 H(s)
       +C_R\left(\|\Delta_{\omega_t}u\|_{L^p(B_R\times Y)}+\frac{\|u\|_{L^p(B_R\times Y)}}{(s-r)^2}\right).
$$
We now apply the standard iteration argument with
$$
 r_j=R-\frac{R}{2^{j+1}},\qquad j=0,1,\ldots.
$$
Since $\sum_{j=0}^\infty 8^{-j}4^j<\infty$ and
$8^{-j}H(r_j)\to0$ for each fixed $t$, it follows that
$$
 \mathcal H_{t,p}(u;B_{R/2})
 \le C_R\left(
 \|\Delta_{\omega_t}u\|_{L^p(B_R\times Y)}
 +\|u\|_{L^p(B_R\times Y)}\right).
$$
A finite covering of $D'$ by such balls completes the proof.
\end{proof}

\begin{remark}
The proof uses only the relative $C^0$ convergence of
$\omega_t-\omega_t^0$ in Proposition
\ref{loc:prop:fong-liu}. In particular, the constant scalar
curvature assumption is not needed for this estimate.
\end{remark}

\subsection{Higher derivatives and smooth convergence}
\label{sec:projectable-bootstrap}

We now apply the weighted estimate of Theorem \ref{thm:scalar-cz}
to successive derivatives of the potential $\varphi_t$ and the
logarithmic volume density $F_t$. Since the product coordinates need not be holomorphic,
differentiation in these coordinates need not commute with $dd^c$.
We solve this problem by choosing suitable vector fields.

Recall that we work in a smooth trivialization $\pi^{-1}(D)\simeq D\times Y$.
A vector field $X$ on $\pi^{-1}(D)$ is called \emph{projectable} if there is
a vector field $\bar X$ on $D$ such that
$$
 d\pi(X)=\bar X\circ\pi.
$$
In other words, the projection of $X$ is the same at all points of
a given fiber. We only use the following two types of projectable fields:
the real coordinate fields on $D$, lifted by keeping the point of
$Y$ fixed, and a finite collection of smooth vector fields spanning
$TY$, extended independently of the base point. The latter can be
constructed using a partition of unity on $Y$. We denote this collection
of horizontal and vertical vector fields by $\mathscr X$.

Note that the projection of each
vector field in $\mathscr X$ is a constant vector field with respect to the chosen base coordinates, possibly zero.
Moreover, the vector fields are defined on the whole fiber, so we can apply
Theorem \ref{thm:scalar-cz} to the differentiated functions without
introducing extra cutoff functions in the fiber directions.

For an ordered list $I=(X_1,\ldots,X_k)$ of fields in $\mathscr X$,
we write
$$
 |I|=k,\qquad D_I=X_k\cdots X_1,\qquad
 \mathcal L_I=\mathcal L_{X_k}\cdots\mathcal L_{X_1}.
$$
So $D_I$ acts on functions and $\mathcal L_I$ acts on general tensors. For the
empty list both operators are defined to be the identity. We use the following notation
$$
 [T]_t=(T_{BB},t^{-1/2}T_{BY},t^{-1}T_{YY}),\qquad
 |T|_t=|[T]_t|,\qquad \|T\|_{L^p_t}=\|[T]_t\|_{L^p}.
$$
We also suppress the domain in the weighted semi-norm of the preceding
subsection, writing
$$
 \Htp(u)=\|D_B^2u\|_{L^p}
 +t^{-1/2}\|D_B\nabla_Yu\|_{L^p}
 +t^{-1}\bigl(\|\nabla_Y^2u\|_{L^p}+\|\nabla_Yu\|_{L^p}\bigr).
$$
Recall that all the $L^p$ norms we use are defined with respect to a fixed smooth product volume form.

\begin{theorem}[Higher-order estimates on regular tubes]
\label{thm:local-regularity-criterion}
For every $D'\subset\subset D$, every $I$ as above and every
$1<p<\infty$, the cscK metrics $\omega_t$ satisfy
\begin{equation}\label{eq:full-projectable-estimates}
 \|D_I\varphi_t\|_{L^p}+\|D_IF_t\|_{L^p}
 +\Htp(D_I\varphi_t)+\Htp(D_IF_t)\le C_{I,p}
\end{equation}
and $\|\mathcal L_I\omega_t\|_{L^p_t}\le C_{I,p}$ on $\pi^{-1}(D')$.
The constants may depend on $D'$ and $D$, but are independent of
$t$ for all $t>0$ small enough. Moreover, for every $k\ge0$,
$$
 \|[\omega_t-\omega_t^0]_t\|_{C^k(\pi^{-1}(D'))}
 +\|F_t-\pi^*f\|_{C^k(\pi^{-1}(D'))}\longrightarrow0 .
$$
In particular, $\omega_t\to\pi^*\omega_B$ smoothly in fixed
coordinates, and $t^{-1}\omega_t|_{Y_b}\to\sigma_b$ smoothly in
both the base and fiber variables.
\end{theorem}

We begin by computing the commutator of $\mathcal L_X$ with $dd^c$. For $X\in\mathscr X$,
put $\mathcal K_X=\mathcal L_XJ$. We claim that its image is vertical. In fact, if $V$ is projectable
with projection $\bar V$, then $JV$ projects to $J_B\bar V$, and
$$
 \begin{aligned}
 d\pi\bigl((\mathcal L_XJ)V\bigr)
 &=d\pi\bigl([X,JV]-J[X,V]\bigr)\\
 &=\bigl([\bar X,J_B\bar V]-J_B[\bar X,\bar V]\bigr)\circ\pi\\
 &=\bigl((\mathcal L_{\bar X}J_B)\bar V\bigr)\circ\pi=0 .
 \end{aligned}
$$
The last equality holds because both $\bar X$ and $J_B$ have
constant coefficients on $D$. Since projectable fields span the
tangent space, this proves the assertion.

Using $d^cu=-\frac12du\circ J$, we get
$$
 \mathcal L_X(d^cu)=d^c(Xu)-\frac12du\circ \mathcal K_X.
$$
Since $d$ commutes with $\mathcal L_X$, it follows that
\begin{equation}\label{eq:ddc-projectable-commutator}
 dd^c(Xu)=\mathcal L_X(dd^cu)+\mathcal C_Xu,\qquad
 \mathcal C_Xu=\frac12d(du\circ \mathcal K_X).
\end{equation}
In particular, the one-form $du\circ \mathcal K_X$ involves only fiber
derivatives of $u$, even when evaluated on a horizontal vector.

\begin{lemma}\label{lem:projectable-commutator}
For every $1<p<\infty$ and every $X\in\mathscr X$,
$$
 \|\mathcal C_Xu\|_{L^p_t}+\|dd^cu\|_{L^p_t}
 \le C_p\Htp(u).
$$
More generally, for $\mathcal C_Iu=dd^cD_Iu-\mathcal L_I(dd^cu)$
and $|I|\ge1$, we have
\begin{equation}\label{eq:iterated-commutator}
 \|\mathcal C_Iu\|_{L^p_t}
 \le C_{I,p}\sum_{|J|<|I|}\Htp(D_Ju).
\end{equation}
The sum is over shorter lists of fields in $\mathscr X$, including
the empty list.
\end{lemma}

\begin{proof}
The estimate for $dd^cu$ follows directly from \eqref{eq:ddc-bound}. To
estimate the commutator, let $K$ be any smooth endomorphism
with vertical image and put $\mathcal E_Ku=\frac12d(du\circ K)$.
Using the connection $\nabla$ of a fixed product metric, we obtain
$$
 2\mathcal E_Ku(V,W)
 =\nabla^2u(V,KW)-\nabla^2u(W,KV)+du\bigl((\nabla_VK)W-(\nabla_WK)V\bigr).
$$
Since the product connection preserves vertical vectors, each Hessian
has at least one vertical argument, and all the first order derivatives
of $u$ on the right are vertical. More explicitly,
$$
 \begin{aligned}
 |(\mathcal E_Ku)_{BB}|
 &\le C\bigl(|D_B\nabla_Yu|+|\nabla_Yu|\bigr),\\
 |(\mathcal E_Ku)_{BY}|
 &\le C\bigl(|D_B\nabla_Yu|+|\nabla_Y^2u|+|\nabla_Yu|\bigr),\\
 |(\mathcal E_Ku)_{YY}|
 &\le C\bigl(|\nabla_Y^2u|+|\nabla_Yu|\bigr).
 \end{aligned}
$$
Multiplying these inequalities by $1$, $t^{-1/2}$ and $t^{-1}$,
respectively, and taking $L^p$ norms gives
$\|\mathcal E_Ku\|_{L^p_t}\le C_{K,p}\Htp(u)$. Taking $K=\mathcal K_X$, we obtain
the first assertion.

For the second assertion, observe that for $V\in\mathscr X$,
$$
 \mathcal L_V(\mathcal E_Ku)
 =\mathcal E_K(Vu)+\mathcal E_{\mathcal L_VK}u.
$$
The endomorphism $\mathcal L_VK$ still has vertical image: for any
vector field $W$, the bracket $[V,KW]$ is vertical by the projectability of $V$,
and so is $K[V,W]$. For example, applying
\eqref{eq:ddc-projectable-commutator} twice gives
$$
 dd^c(VXu)-\mathcal L_V\mathcal L_X(dd^cu)
 =\mathcal E_{\mathcal K_V}(Xu)+\mathcal E_{\mathcal K_X}(Vu)
   +\mathcal E_{\mathcal L_V\mathcal K_X}u.
$$
Repeating the same calculation, we can express $\mathcal C_Iu$ as a sum
of terms of the form $\mathcal E_K(D_Ju)$ with $|J|<|I|$. The estimate just
proved for $\mathcal E_K$ implies \eqref{eq:iterated-commutator}.
\end{proof}

With this preparation, we can prove Theorem \ref{thm:local-regularity-criterion}.

\begin{proof}[Proof of Theorem \ref{thm:local-regularity-criterion}]
Recall that
$$
 \alpha_t=\chi+t\theta,\qquad
 \omega_t=\alpha_t+dd^c\varphi_t,\qquad
 \Psi_t:=\chi+dd^cF_t=-\Ric(\omega_t).
$$
We shall use the volume and scalar curvature equations in the form
\begin{equation}\label{eq:coupled-wedge}
 \omega_t^n=c_te^{F_t}\theta^n,\qquad
 n\Psi_t\wedge\omega_t^{n-1}=\lambda_t\omega_t^n.
\end{equation}
Writing both equations as identities of top forms allows us
to differentiate them effectively by vector fields
in $\mathscr X$ which may not be holomorphic.

\medskip
\noindent\emph{Step 1. The induction and the estimates of order zero.}

We first prove \eqref{eq:full-projectable-estimates} together with
\begin{equation}\label{eq:induction-forms}
 \|\mathcal L_I\omega_t\|_{L^p_t}
 +\|\mathcal L_I\Psi_t\|_{L^p_t}\le C_{I,p}
\end{equation}
by induction on $|I|$, for every $1<p<\infty$. At each step we may start on a slightly
larger tube and pass to a smaller one when applying Theorem
\ref{thm:scalar-cz}. Since the number of steps for any given
order is finite, the final tube can be any prescribed $\pi^{-1}(D')$
with $D'\subset\subset D$.

We start with a simple observation. By
\eqref{loc:eq:relative-limit}, $\omega_t$ is uniformly equivalent to
$\omega_t^0=\pi^*\omega_B+t\rho_0$. In the frame
$(\partial_x,t^{-1/2}\partial_y)$, the components of $\omega_t$
are uniformly bounded and its volume form is bounded away from zero.
Consequently, for any real two-forms $A_1,\ldots,A_n$,
\begin{equation}\label{eq:weighted-wedge}
 \left|\frac{A_1\wedge\cdots\wedge A_n}{\omega_t^n}\right|
 \le C\prod_{i=1}^n|A_i|_t.
\end{equation}
Also, for every $I$,
$$
 |\mathcal L_I\chi|_t+|\mathcal L_I\alpha_t|_t\le C_I.
$$
Indeed, projectability implies that $\mathcal L_I\chi$ is the pullback
of a form on the base. 

For the empty list, the equations for the two functions are
$$
 \Delta_{\omega_t}\varphi_t=n-\tr_{\omega_t}\alpha_t,\qquad
 \Delta_{\omega_t}F_t=\lambda_t-\tr_{\omega_t}\chi .
$$
Both right hand sides are uniformly bounded. Since $\varphi_t$ and $F_t$
are bounded by \eqref{loc:eq:initial}, Theorem \ref{thm:scalar-cz}
gives us
$$
 \Htp(\varphi_t)+\Htp(F_t)\le C_p .
$$
The bound for $\omega_t$ follows from the metric comparison, and
the bound for $\Psi_t$ follows from Lemma \ref{lem:projectable-commutator}
applied to $F_t$. This proves the estimates of order zero.

\medskip
\noindent\emph{Step 2. Estimates for the potential and the metric.}

Suppose the assertions hold for lists of length less than $k$ and
for every finite exponent $p>1$. Let $|I|=k$ and write $D_I=XD_J$
with $|J|=k-1$. We first prove
\begin{equation}\label{eq:ordinary-top-derivatives}
 \|D_I\varphi_t\|_{L^p}+\|D_IF_t\|_{L^p}\le C_{I,p}.
\end{equation}
Since all the weights on the second derivatives in $\Htp$ are at least
one, the ordinary $L^p$ norm together with $\Htp$ controls the
fixed $W^{2,p}$ norm on a smaller tube, by interpolation for the first order
derivatives. Applying this to $D_J\varphi_t$ and $D_JF_t$ proves
\eqref{eq:ordinary-top-derivatives}. In particular, $D_IF_t$ itself
is already under control.

Apply $\mathcal L_I$ to the volume equation in \eqref{eq:coupled-wedge}.
When all $k$ derivatives fall on one of the $n$ metric factors, their total
contribution is $n\mathcal L_I\omega_t\wedge\omega_t^{n-1}$. On the
right hand side, the term containing the highest derivative of $F_t$ is
$c_te^{F_t}(D_IF_t)\theta^n$. Dividing by $\omega_t^n$, we get
$$
 \frac{n\mathcal L_I\omega_t\wedge\omega_t^{n-1}}{\omega_t^n}
       =D_IF_t+R_I .
$$

In general, the remaining terms on the left hand side have derivatives
distributed among at least two metric factors. Thus each factor
is differentiated fewer than $k$ times. On the right hand side, we have only
shorter derivatives of $F_t$ and fixed smooth functions of the form
$\mathcal L_{J'}(\theta^n)/\theta^n$. The order of the vector fields in
each factor is inherited from $I$, so we do not need to interchanged
any two derivatives here. By \eqref{eq:weighted-wedge}, the induction
hypothesis and H\"older's inequality, $\|R_I\|_{L^p}\le C_{I,p}$.
Indeed, for a product of $a$ factors it suffices to use the estimates
at exponent $ap$ for the individual factors.

Using
\begin{equation}\label{eq:metric-word}
 \mathcal L_I\omega_t
 =\mathcal L_I\alpha_t+dd^cD_I\varphi_t-\mathcal C_I\varphi_t,
\end{equation}
we obtain
$$
 \Delta_{\omega_t}D_I\varphi_t
 =D_IF_t+R_I-\tr_{\omega_t}\mathcal L_I\alpha_t
                     +\tr_{\omega_t}\mathcal C_I\varphi_t .
$$
The last term is bounded in $L^p$ by \eqref{eq:iterated-commutator}
and the induction hypothesis. All the other terms have already
been controlled. Combining Theorem \ref{thm:scalar-cz} and
\eqref{eq:ordinary-top-derivatives} now, we get
$$
 \Htp(D_I\varphi_t)\le C_{I,p}.
$$
Back to \eqref{eq:metric-word} and using
Lemma \ref{lem:projectable-commutator}, we conclude that
$\|\mathcal L_I\omega_t\|_{L^p_t}\le C_{I,p}$ for every $1<p<\infty$.

\medskip
\noindent\emph{Step 3. Estimates for the density.}

We can now differentiate the scalar curvature equation in
\eqref{eq:coupled-wedge}. Applying $\mathcal L_I$, isolating the
term in which all derivatives fall on $\Psi_t$, and dividing by
$\omega_t^n$, we get
$$
 \frac{n\mathcal L_I\Psi_t\wedge\omega_t^{n-1}}{\omega_t^n}
 =\lambda_t\frac{\mathcal L_I(\omega_t^n)}{\omega_t^n}
 -n\frac{\mathcal L_I(\Psi_t\wedge\omega_t^{n-1})
             -\mathcal L_I\Psi_t\wedge\omega_t^{n-1}}{\omega_t^n}.
$$
In the last numerator, every term has at least one derivative on
a metric factor. Thus $\Psi_t$ is differentiated at most $k-1$
times. The only terms which require the new metric estimate from
Step 2 are those containing $\mathcal L_I\omega_t$. For example,
by \eqref{eq:weighted-wedge},
$$
 \left\|\frac{\Psi_t\wedge\mathcal L_I\omega_t
                      \wedge\omega_t^{n-2}}{\omega_t^n}\right\|_{L^p}
 \le C\|\Psi_t\|_{L^{2p}_t}\|\mathcal L_I\omega_t\|_{L^{2p}_t}
 \le C_{I,p}.
$$
The first factor is controlled at order zero, and the second by
Step 2 with exponent $2p$. The other products are estimated in the
same way. Since $\lambda_t$ is bounded and constant on $X$, we
obtain $\|\tr_{\omega_t}\mathcal L_I\Psi_t\|_{L^p}\le C_{I,p}$.

As in Step 2, we can write
$$
 \mathcal L_I\Psi_t
 =\mathcal L_I\chi+dd^cD_IF_t-\mathcal C_IF_t.
$$
Taking trace with respect to $\omega_t$ and using \eqref{eq:iterated-commutator}, we get
$\|\Delta_{\omega_t}D_IF_t\|_{L^p}\le C_{I,p}$. Applying
Theorem \ref{thm:scalar-cz} and then Lemma
\ref{lem:projectable-commutator}, we conclude that
$$
 \Htp(D_IF_t)+\|\mathcal L_I\Psi_t\|_{L^p_t}\le C_{I,p}.
$$
This completes the induction.

\medskip
\noindent\emph{Step 4. Smooth convergence in fixed coordinates.}

We now explain how to pass from the Lie derivative bounds to bounds
for ordinary derivatives of the normalized components. In product
coordinates,
$$
 (\mathcal L_XT)_{ab}
 =X(T_{ab})+T_{cb}\partial_aX^c+T_{ac}\partial_bX^c.
$$
For a horizontal $X\in\mathscr X$, the last two terms vanish. For a
vertical $X$, $\partial_aX^c$ can be nonzero only if both
$a$ and $c$ are vertical indices. Thus in either case all components
of $T$ in this identity belong to the same block. Multiplying by
the weight of that block introduces no additional factors of $t$.

On each smaller coordinate chart the coordinate vector fields are smooth
linear combinations of the fields in $\mathscr X$. Applying the
above identity repeatedly and using
\eqref{eq:full-projectable-estimates} and \eqref{eq:induction-forms}
therefore gives us
$$
 \|[\omega_t]_t\|_{W^{\ell,p}}+\|[\Psi_t]_t\|_{W^{\ell,p}}
       +\|F_t\|_{W^{\ell,p}}\le C_{\ell,p}
$$
for every $\ell\ge0$ and $1<p<\infty$. Taking $p>2n$ and
$\ell=k+1$, by Sobolev embedding on the fixed product, we get
\begin{equation}\label{eq:simultaneous-smooth-bounds}
 \|[\omega_t]_t\|_{C^k}+\|[dd^cF_t]_t\|_{C^k}
                   +\|F_t\|_{C^k}\le C_k .
\end{equation}
Here we used $\Psi_t=\chi+dd^cF_t$ and the fact that $\chi$ is a
pullback form. The normalized components of $\omega_t^0$ also have
uniform bounds of every order, since they are
$$
 \bigl((\pi^*\omega_B)_{BB}+t(\rho_0)_{BB},\
               \sqrt t\,(\rho_0)_{BY},\ (\rho_0)_{YY}\bigr).
$$

By \eqref{loc:eq:relative-limit} and \eqref{loc:eq:canonical-limit},
both $[\omega_t-\omega_t^0]_t$ and $F_t-\pi^*f$ tend uniformly to
zero on compact regular tubes. The bounds in $C^{k+1}$ implies
subsequential convergence in $C^k$ on a smaller tube, and the
uniform limits force every such limit to be zero. This is the
fixed background case of the boundedness-implies-convergence
principle of Jian-Shi \cite[Theorem 1.1]{JS}.

Finally, dropping the weights gives us smooth convergence of $\omega_t$ to
$\pi^*\omega_B$, while keeping the vertical weight gives us smooth convergence
of $t^{-1}\omega_t|_{Y_b}$ to $\sigma_b$.
\end{proof}

Note that the convergence $F_t\to\pi^*f$ in fixed $C^k$ norms does not by
itself imply the desired Ricci convergence. For example, we need the vertical
component of $dd^c(F_t-\pi^*f)$ to be $o(t)$, whereas ordinary
smooth convergence only provides the weaker bound $o(1)$. To obtain the extra factor
of $t$, we need to apply the weighted estimate once more.

\begin{corollary}\label{cor:relative-ricci}
For the cscK family under consideration,
for every $k\ge0$ and every compact regular tube,
\begin{equation}\label{eq:relative-ricci-conclusion}
 \|[\operatorname{Ric}(\omega_t)+\pi^*\omega_B]_t\|_{C^k}
                          \longrightarrow0.
\end{equation}
In particular,
$$
 \sup|\operatorname{Ric}(\omega_t)|_{\omega_t}\le C,
 \qquad
 \sup|\operatorname{Ric}(\omega_t)+\pi^*\omega_B|_{\omega_t}\to0.
$$
Here $C$ may depend on the regular tube we choose.
\end{corollary}

\begin{proof}
Put $G_t=F_t-\pi^*f$. Since $\omega_B=\chi_B+dd^cf$, we have
$$
 \Ric(\omega_t)+\pi^*\omega_B=-dd^cG_t,\qquad
 \Delta_{\omega_t}G_t=\lambda_t-\tr_{\omega_t}\pi^*\omega_B.
$$
We already know that $G_t\to0$ uniformly on compact regular tubes.
The same holds for its Laplacian. Indeed, $\lambda_t\to m$, while
in the normalized frame the metric converges to a block diagonal
metric with horizontal block $\omega_B$. The horizontal block of
the inverse matrix thus converges to $\omega_B^{-1}$, and hence
$\tr_{\omega_t}\pi^*\omega_B\to m$.

Choose $D'\subset\subset D''\subset\subset D$. By
\eqref{eq:ddc-bound} and Theorem \ref{thm:scalar-cz},
$$
 \begin{aligned}
 \|[dd^cG_t]_t\|_{L^p(\pi^{-1}(D'))}
 &\le C\Htp(G_t;D')\\
 &\le C_p\bigl(\|\Delta_{\omega_t}G_t\|_{L^p(X_{D''})}
                         +\|G_t\|_{L^p(X_{D''})}\bigr)
 \longrightarrow0 .
 \end{aligned}
$$
On the other hand, \eqref{eq:simultaneous-smooth-bounds} provides us
uniform bounds for $[dd^cG_t]_t$ in every $C^k$ norm, since
$dd^c\pi^*f$ has only horizontal components. As in Step 4 above,
any subsequential $C^k$ limit must vanish, by the $L^p$
convergence. A finite covering argument gives
\eqref{eq:relative-ricci-conclusion} on every compact regular tube.
The last two assertions follow from $|T|_{\omega_t}\le C|T|_t$
and the uniform bound for $|\pi^*\omega_B|_{\omega_t}$.
\end{proof}

Based on the above results, we can finish the proof of Theorem \ref{thm:intro-smooth}.

\begin{proof}[Proof of Theorem \ref{thm:intro-smooth}]
Proposition \ref{loc:prop:global-convergence} proves the uniform
convergence of $F_t$ on $X$. The local assertions in fixed
coordinates follow from Theorem \ref{thm:local-regularity-criterion}
and Corollary \ref{cor:relative-ricci}. It remains to prove
\eqref{eq:intro-weighted}.

\medskip
\noindent\emph{Step 1. Rescale the base coordinates.}

Set $T_t=\omega_t-\omega_t^0$. For $b$ in a compact subset of $D$,
consider the map
$$
 \Phi_{t,b}(\zeta,y)=(b+\sqrt t\,\zeta,y)
$$
on a fixed ball in the $\zeta$ variables times $Y$, and put
$$
 \widetilde g_{t,b}=t^{-1}\Phi_{t,b}^*g_t^0,\qquad
 \widetilde T_{t,b}=t^{-1}\Phi_{t,b}^*T_t.
$$
Each horizontal argument of the pullback contributes a factor of
$\sqrt t$, while each vertical argument is unchanged. Thus the
three blocks of $\widetilde T_{t,b}$ are precisely
$$
 \bigl((T_t)_{BB},\ t^{-1/2}(T_t)_{BY},\
                   t^{-1}(T_t)_{YY}\bigr)\circ\Phi_{t,b}.
$$
Each differentiation in $\zeta$ contributes another factor of
$\sqrt t$. The convergence of $[T_t]_t$ in all fixed $C^k$ norms
therefore gives $\widetilde T_{t,b}\to0$ smoothly, uniformly in $b$.

\medskip
\noindent\emph{Step 2. Pass to covariant derivatives and scale back.}

In the same coordinates the reference metrics $\widetilde g_{t,b}$
are uniformly equivalent to a fixed product metric, and their
coefficients and inverses have uniform bounds of all orders. Hence
the Christoffel symbols and their derivatives are uniformly bounded.
For instance, suppressing $t,b$, we have
$$
 (\nabla^{\widetilde g}\widetilde T)_{abc}
 =\partial_a\widetilde T_{bc}
   -\widetilde\Gamma^d_{ab}\widetilde T_{dc}
   -\widetilde\Gamma^d_{ac}\widetilde T_{bd}.
$$
Iterating this formula gives
$|(\nabla^{\widetilde g_{t,b}})^j\widetilde T_{t,b}|_{\widetilde g_{t,b}}
\to0$ for every $j$.

A constant rescaling does not change the Levi-Civita connection.
Since $(\nabla^{g_t^0})^jT_t$ is a covariant tensor of rank $j+2$,
the rescaled metric contributes $t^{(j+2)/2}$ to its norm. The
factor $t^{-1}$ in $\widetilde T_{t,b}$ leaves exactly $t^{j/2}$:
$$
 |(\nabla^{\widetilde g_{t,b}})^j\widetilde T_{t,b}|_{\widetilde g_{t,b}}
 =\left(t^{j/2}|(\nabla^{g_t^0})^jT_t|_{g_t^0}\right)\circ\Phi_{t,b}.
$$
Evaluating at $\zeta=0$ and varying $b$ proves
\eqref{eq:intro-weighted}.
\end{proof}

\begin{remark}\label{rem:flat-fiber-curvature}
For fibers with finite torus covers, the method of Hein-Tosatti \cite{HTtorus} adapts here to give the following strong estimates for curvature.
\emph{Suppose that every regular fiber admits a finite \'etale cover
by a complex torus. For every \(K\subset\subset B^\circ\) and
integer \(j\ge0\),
\[
 \sup_{\pi^{-1}K}|\nabla_{g_t}^{\,j}\Rm(g_t)|_{g_t}
       \le C_{K,j}.
\]
For the reference metric \(g_t^0\) associated with
\(\omega_t^0=\pi^*\omega_B+t\rho_0\), we also have
\[
 \sup_{\pi^{-1}K}
 |(\nabla^{g_t^0})^j(\omega_t-\omega_t^0)|_{g_t^0}
       \longrightarrow0.
\]}
The proof follows the same geometric steps as \cite{HTtorus}.
We can first pass to the holomorphic universal cover of a regular torus tube.
Then  stretch the fiber coordinates by \(w\mapsto w/\sqrt t\), and use the homogeneous semi-flat model to obtain uniform metric equivalence on fixed charts.
Then we can apply interior regularity upstairs and descend the estimates. Instead of Hein-Tosatti's estimates for the Calabi-Yau equation, we shall use the following fact on the interior regularity for cscK metrics: {\em Suppose a smooth K\"ahler metric \(g\) on \(B_2\subset\C^n\) satisfies
\(C^{-1}I\le g\le CI\) and has constant scalar curvature \(s\)
with \(|s|\le C\). Then, for every integer \(k\ge0\),
 $$\|g\|_{C^k(B_1)}\le C_k.$$}This lemma should be standard,  see, for example \cite[Proposition 4.2]{ChenCheng}.
\end{remark}

\section{Asymptotic expansions}\label{sec:further-csck}\label{sec:adiabatic}

We now use Theorem \ref{thm:intro-smooth} to prove Theorems
\ref{main:relative-expansion} and \ref{main:adiabatic}. On a regular tube, we can solve
a Poisson equation on each fiber, but the solution is determined only
up to the pullback of a function on the base. We shall therefore first keep the base
metric $h_t$ fixed and determine the part of the potential with zero
fiber average. When the fibration is smooth over the whole compact
base, we can further solve the averaged equations on $B$, with which we can prove
the full expansion in Theorem \ref{main:adiabatic}.

\subsection{Expansion on regular tubes}
\label{sec:first-nonbasic}

As in Section \ref{sec:higher-orders}, we work in a smooth
trivialization $\pi^{-1}(D)\simeq D\times Y$. Put
$$
 a=\int_{Y_b}\frac{\sigma_b^r}{r!},\qquad
 \Pi u(b)=\frac1a\int_{Y_b}u\,\frac{\sigma_b^r}{r!},\qquad
 Qu=u-\pi^*(\Pi u).
$$
The volume $a$ is independent of $b$, since $\sigma_b$ is cohomologous
to $\theta|_{Y_b}$ and $\theta$ is closed. In Lemma \ref{lem:product-cz}
we used a fixed volume form on $Y$. Here we shall use the volume form of
$\sigma_b$ so that
$$
 \Pi\Delta_F u=0,\qquad
 (\Delta_F u)|_{Y_b}=\Delta_{\sigma_b}(u|_{Y_b}).
$$
We write $\Pi_b$ for the average operator on $Y_b$.

We shall solve the Poisson equation on each fiber and then differentiate the
solution in the base directions. For this purpose we need the
following estimates for the fiberwise Green operator.

\begin{lemma}[Parametrized Green operator]
\label{lem:parameter-green}
For each $b\in D$ and $g\in C^\infty(Y)$ there is a unique smooth
function $v=\mathcal G_b g$ satisfying
$$
 \Delta_{\sigma_b}v=g-\Pi_b g,\qquad \Pi_b v=0.
$$
The operators $\mathcal G_b$ depend smoothly on $b$. More precisely,
for every $K\subset\subset D$, $k\ge0$, $0<\alpha<1$ and every
multi-index $\gamma$ in the real base coordinates, we have
$$
 \|(\partial_b^\gamma\mathcal G_b)g\|_{C^{k+2,\alpha}(Y)}
 \le C\|g\|_{C^{k,\alpha}(Y)},\qquad b\in K,
$$
where $C$ is independent of $b$ and $g$.
\end{lemma}

\begin{proof}
The smooth dependence of the normalized solution on the base point has already been used by Hein-Tosatti \cite[\S3.2, Lemma 3.8, (3.31)]{HT21}.
We give the short argument for the operator estimates here.

Since the kernel of $\Delta_{\sigma_b}$ consists of the constants,  to invert the operator on a fixed
fiber,  we put
$$
 A_b=\Delta_{\sigma_b}+\Pi_b:
 C^{k+2,\alpha}(Y)\longrightarrow C^{k,\alpha}(Y).
$$
Note that both the coefficients of $\Delta_{\sigma_b}$ and the volume form
defining $\Pi_b$ depend smoothly on $b$. 

We claim that $A_b$ is invertible.  In fact, taking the average of $A_b u=g$ gives us $\Pi_bu=\Pi_bg$.
It remains to solve $\Delta_{\sigma_b}u=g-\Pi_bg$ with this
prescribed average. This follows from the solvability
of the Poisson equation and the Schauder estimates.  Note that
$\mathcal G_b=A_b^{-1}-\Pi_b$.

A Neumann series about
any fixed $b_0$ gives a uniform bound for $A_b^{-1}$ near $b_0$.
We also have the familiar formula for differentiating inverse:
$$
 \partial_i A_b^{-1}=-A_b^{-1}(\partial_i A_b)A_b^{-1}.
$$
Repeated differentiation and use a finite covering of $K$, we can obtain the
desired estimates.
\end{proof}

For a function $g$ on the tube we write
$(\mathcal Gg)(b,\cdot)=\mathcal G_b(g(b,\cdot))$. Consequently,
$$
 \partial_i(\mathcal Gg)
 =(\partial_i\mathcal G_b)g(b,\cdot)
       +\mathcal G_b(\partial_i g(b,\cdot)).
$$
Thus if $g$ tends to zero smoothly, so does $\mathcal Gg$, including
all its derivatives in the base directions. In what follows, convergence
and the estimates $O(t^j)$ and $o(t^j)$ are always understood in every
fixed $C^k$ norm on compact regular tubes, unless otherwise specified.

We first explain the functions to expand.  Since
$\rho_0=\theta+dd^c\psi$ restricts to $\sigma_b$ on $Y_b$,
we shall subtract $t\psi$ from $\varphi_t$ before taking the fiber average.
Put
\begin{equation}\label{eq:decomposition}
 \begin{aligned}
 b_t&=\Pi(\varphi_t-t\psi), & W_t&=t^{-1}Q(\varphi_t-t\psi),\\
 \delta_t&=\Pi F_t-f,     & Z_t&=t^{-1}QF_t.
 \end{aligned}
\end{equation}
Then $\Pi W_t=\Pi Z_t=0$. With $h_t=\chi_B+dd^cb_t$ we have
\begin{equation}\label{eq:direct-decomposition}
 \omega_t=\pi^*h_t+t(\rho_0+dd^cW_t),\qquad
 F_t=\pi^*(f+\delta_t)+tZ_t.
\end{equation}
Thus to prove an asymptotic expansion of $\omega_t$ relative to $h_t$, it suffices to expand the function $W_t$.

The reason for dividing both functions by $t$ is as follows. Restrict
\eqref{eq:direct-decomposition} and \eqref{loc:eq:scalar} to $Y_b$, and
write $dd^c_Y$ for $dd^c$ on the fiber, we obtain
$$
 \begin{aligned}
 dd^c_Y W_t&=t^{-1}\omega_t|_{Y_b}-\sigma_b,\\
 dd^c_Y Z_t&=-t^{-1}\bigl(\Ric(\omega_t)+\pi^*\omega_B\bigr)|_{Y_b}.
 \end{aligned}
$$
Both right hand sides tend to zero smoothly by the vertical
estimates in Theorem \ref{thm:intro-smooth}. Taking the
$\sigma_b$-trace, we have $\Delta_FW_t,\Delta_FZ_t\to0$.  Then apply Lemma \ref{lem:parameter-green}, we obtain
$$
 W_t=\mathcal G\Delta_FW_t\longrightarrow0,\qquad
 Z_t=\mathcal G\Delta_FZ_t\longrightarrow0.
$$
In particular, if $V$ is vertical and $U$ is any fixed vector
field,  we have $t^{-1}\omega_t(V,U)\to\rho_0(V,U)$ smoothly.
Comparing the horizontal components in \eqref{eq:direct-decomposition}
and taking the average of $F_t$, we also obtain
$h_t\to\omega_B$ and $\delta_t\to0$. In particular, $h_t$ is
positive on each smaller coordinate ball for all sufficiently small $t$.

We next write the equations for $W_t$ and $Z_t$ in a form which
make sense also at $t=0$. The volume form of $\omega_t$ vanishes to
order $r$. In fact, in the expansion of $\omega_t^n$ using
\eqref{eq:direct-decomposition}, at most $m$ factors can come
from $\pi^*h_t$. Dividing \eqref{eq:density} by $t^r n!$ and
letting $t$ tend to zero, we therefore find
$$
 \frac{\pi^*\omega_B^m}{m!}\wedge\frac{\rho_0^r}{r!}
 =\frac{v_0}{V_\theta}e^{\pi^*f}\frac{\theta^n}{n!}.
$$
Here we use $t^{-r}c_t\to v_0/V_\theta$ by
\eqref{loc:eq:volume-polynomial}.

At this moment let $h$ be any fixed positive form on the base and
$W$ any function with $\Pi W=0$. For $s>0$ small, we put
$$
 \Omega_s=\pi^*h+s(\rho_0+dd^cW),\qquad
 \mathscr D(s,h,W)=\log\frac{\Omega_s^n}{c_s e^{\pi^*f}\theta^n}.
$$
We use $s$ to emphasize that $h$ and $W$ are fixed when
expanding this expression. After cancelling $s^r$, the numerator
and the denominator in the quotient are polynomials in $s$ with
positive constant terms for $W$ close to zero. Thus $\mathscr D$
extends smoothly to $s=0$. In the leading term, wedging with
$\pi^*h^m$ leaves only the restriction of $\rho_0+dd^cW$ to the
fiber. Writing $A_W=\sigma_b+dd^c_YW$ on $Y_b$ and using the
above volume identity, we get
\begin{equation}\label{eq:volume-zero}
 \mathscr D(0,h,W)
 =\log\frac{h^m}{\omega_B^m}+\log\frac{A_W^r}{\sigma_b^r}.
\end{equation}

The scalar curvature equation involves the inverse of $\Omega_s$.
To see why it also has a limit, let $\kappa$ be a form on the base
and $Z$ a function with $\Pi Z=0$. Differentiating the logarithm
of the determinant with respect to a new variable $\tau$, we have
$$
 \begin{aligned}
 \mathscr S(s,h,W;\kappa,Z)
 &:=\tr_{\Omega_s}(\pi^*\kappa+sdd^cZ)\\
 &=\left.\frac{d}{d\tau}\right|_{\tau=0}
    \mathscr D(s,h+\tau\kappa,W+\tau Z).
 \end{aligned}
$$
The second line is smooth at $s=0$. Differentiating
\eqref{eq:volume-zero} gives
\begin{equation}\label{eq:trace-zero}
 \mathscr S(0,h,W;\kappa,Z)=\tr_h\kappa+\Delta_{A_W}Z.
\end{equation}
For our given family of cscK metrics, set $\kappa_t=\omega_B+dd^c\delta_t$.
Then $-\Ric(\omega_t)=\pi^*\kappa_t+tdd^cZ_t$ by
\eqref{loc:eq:scalar}. Thus the two equations for $\omega_t$ are
\begin{equation}\label{eq:exact-system}
 \mathscr D(t,h_t,W_t)=\delta_t+tZ_t,\qquad
 \mathscr S(t,h_t,W_t;\kappa_t,Z_t)=\lambda_t.
\end{equation}

To compute the first term of the expansion, we lift tangent vectors
on the base to vectors orthogonal to the fiber with respect to
$\rho_0$. These lifts are easily seen to be well defined. Let $c_{\rho_0}$ be the form obtained by evaluating
$\rho_0$ on these lifts. In holomorphic submersion coordinates,
$$
 c_{\rho_0}=(\rho_0)_{B\bar B}
       -(\rho_0)_{B\bar Y}\sigma_b^{-1}(\rho_0)_{Y\bar B}.
$$
Although it acts on base vectors, $c_{\rho_0}$ may vary along
the fiber. We write
$$
 q_h=\tr_h c_{\rho_0},\qquad
 \kappa_0(h)=\omega_B+dd^c\log\frac{h^m}{\omega_B^m},
$$
and use $h$ to define the pointwise inner product $\langle c_{\rho_0},\kappa\rangle_h
=\tr(h^{-1}c_{\rho_0}h^{-1}\kappa)$.

Now we can prove Theorem \ref{main:relative-expansion}.

\begin{proof}[Proof of Theorem \ref{main:relative-expansion}]
By \eqref{eq:decomposition} and \eqref{eq:direct-decomposition},
it suffices to prove that for every $N,k\ge0$, the pair $(W_t,Z_t)$ has the following expansion:
\begin{equation}\label{eq:relative-expansion}
 (W_t,Z_t)=\sum_{j=0}^N t^{j+1}\bigl(u_j[h_t],z_j[h_t]\bigr)
                             +O_{C^k}(t^{N+2}).
\end{equation}
We shall also compute the first coefficients:
\begin{equation}\label{eq:relative-leading}
 u_0[h]=-\mathcal G Qq_h,\qquad
 z_0[h]=\mathcal G Q\langle c_{\rho_0},\kappa_0(h)\rangle_h.
\end{equation}

We shall first prove that $W_t$ and $Z_t$ are $O(t)$. Once this
is known, we can find their first coefficients by solving
Poisson equations on the fibers.  The determination of all higher coefficients will follow the same scheme. 

\medskip
\noindent\emph{Step 1. The equations on the fibers.}

Taking the fiber average of the first equation in
\eqref{eq:exact-system} gives $\delta_t=\Pi\mathscr D(t,h_t,W_t)$.
We use this identity to eliminate $\delta_t$ from the second
equation. Namely, for fixed $h$ and $x=(W,Z)$ with
$\Pi W=\Pi Z=0$, put
$$
 \begin{aligned}
 \kappa&=\omega_B+dd^c\Pi\mathscr D(s,h,W),\\
 \mathcal E_h(s,x)
 &=\bigl(Q\mathscr D(s,h,W)-sZ,\ Q\mathscr S(s,h,W;\kappa,Z)\bigr).
 \end{aligned}
$$
Since $\lambda_t$ is constant, $x_t=(W_t,Z_t)$ satisfies
$\mathcal E_{h_t}(t,x_t)=0$.

At $s=0$ the two base terms in \eqref{eq:volume-zero} and
\eqref{eq:trace-zero} disappear under $Q$. In particular,
$\tr_h\kappa$ is constant on each fiber, even though $\kappa$
depends on $W$. Hence
$$
 \mathcal E_h(0,x)=
 \left(Q\log\frac{A_W^r}{\sigma_b^r},\ Q\Delta_{A_W}Z\right).
$$
To linearize at $x=0$, take $W=\tau w$ and $Z=\tau z$. The
derivative of the logarithm at $\tau=0$ is $\Delta_Fw$. In the
second component, $\Delta_{A_{\tau w}}(\tau z)
=\tau\Delta_Fz+O(\tau^2)$. Since $\Pi\Delta_F=0$, we obtain
$$
 L(w,z):=D_x\mathcal E_h(0,0)(w,z)=(\Delta_Fw,\Delta_Fz).
$$
In particular, $L$ is independent of $h$. Its inverse on pairs
with zero fiber average is given by $\mathcal G$ in each component.

\medskip
\noindent\emph{Step 2. The estimate $W_t,Z_t=O(t)$.}

We work on regular tubes over a closed coordinate ball in $D$.
Write $\|\cdot\|_k$ for the  fixed $C^k$ norm. We need two estimates, which will also be useful in the proof of Theorem \ref{main:adiabatic}.

First, for each $k$ we have
\begin{equation}\label{eq:exp-inverse}
 \|L^{-1}g\|_k\le C_k\|g\|_j,\qquad j=k+1.
\end{equation}
Indeed, when we differentiate $\mathcal G_b g(b,\cdot)$ in the
base variables, some derivatives fall on $\mathcal G_b$ and
the others on $g$. Lemma \ref{lem:parameter-green} bounds each
term. One extra derivative of $g$ suffices to control the
H\"older norms in that lemma.

Second, for $x,y$ close to zero and $s\ge0$ small, we have
\begin{equation}\label{eq:exp-difference}
 \|\mathcal E_h(s,x)-\mathcal E_h(s,y)-L(x-y)\|_j
 \le C_j\bigl(s+\|x\|_\ell+\|y\|_\ell\bigr)\|x-y\|_\ell,
\end{equation}
where we may take $\ell=j+4$. To see this, write the expression
inside the norm as
$$
 \int_0^1\bigl(D_x\mathcal E_h(s,y+\tau(x-y))-L\bigr)(x-y)\,d\tau.
$$
The expressions for $\mathscr D$ and $\mathscr S$ use at most two
derivatives of $W$ and $Z$ when $\kappa$ is given. Substituting
$dd^c\Pi\mathscr D$ in $\kappa$ uses at most two more. Differentiating
a fiber integral in the base variables also differentiates the
fixed smooth volume form of $\sigma_b$. Thus after $j$ spatial
derivatives, the mean value theorem applied to the integrand gives
\eqref{eq:exp-difference}. The constants in these estimates are
uniform for $h=h_t$, since $h_t\to\omega_B$ smoothly.

We now use $\mathcal E_{h_t}(t,x_t)=0$ and
$\mathcal E_{h_t}(t,0)=O(t)$. Taking $x=x_t$ and $y=0$ in
\eqref{eq:exp-difference} and applying \eqref{eq:exp-inverse},
we get
$$
 \|x_t\|_k\le C_k\bigl(t+t\|x_t\|_\ell+\|x_t\|_\ell^2\bigr).
$$
The last term involves more derivatives than the left hand side.
This is where we use the smooth convergence already proved.
Interpolation on the same fixed domain gives
$$
 \|x_t\|_\ell^2\le C\|x_t\|_k\|x_t\|_{2\ell-k}
                 =o(1)\|x_t\|_k.
$$
Absorbing this term on the left, we get $\|x_t\|_k\le C_k t$
for every $k$.

\medskip
\noindent\emph{Step 3. Calculation of the first coefficients.}

Since $x_t=O(t)$, the right hand side of
\eqref{eq:exp-difference} is now $O(t^2)$ for $s=t$, $x=x_t$
and $y=0$. It follows that
$$
 Lx_t=-\mathcal E_{h_t}(t,0)+O(t^2).
$$
Thus we only need to compute the term of order $s$ in
$\mathcal E_h(s,0)$ for fixed $h$.

Put $s_1=v_1/v_0$. By \eqref{loc:eq:volume-polynomial},
\begin{equation}\label{eq:cohomological-first-order}
 c_s=\frac{v_0}{V_\theta}s^r(1+s_1s+O(s^2)),\qquad
 \lambda_s=m-s_1s+O(s^2).
\end{equation}
When $W=0$, the matrix of $\Omega_s$ in holomorphic submersion
coordinates is
$$
 \begin{pmatrix}
 h+s(\rho_0)_{B\bar B} & s(\rho_0)_{B\bar Y}\\
 s(\rho_0)_{Y\bar B}   & s\sigma_b
 \end{pmatrix}.
$$
Eliminating the upper right block changes the upper left block
to $h+s c_{\rho_0}$. Thus
$$
 \det\Omega_s=s^r\det\sigma_b\det(h+s c_{\rho_0}),\qquad
 (\Omega_s^{-1})^{B\bar B}=(h+s c_{\rho_0})^{-1}.
$$
The determinant formula gives us
$$
 \mathscr D(s,h,0)=\log\frac{h^m}{\omega_B^m}
                      +s(q_h-s_1)+O(s^2).
$$
For the trace, put $\kappa(s)=\omega_B+dd^c\Pi\mathscr D(s,h,0)$,
so that $\kappa(0)=\kappa_0(h)$. Using the inverse formula, we get
$$
 \begin{aligned}
 \mathscr S(s,h,0;\kappa(s),0)
 &=\tr_{h+s c_{\rho_0}}\kappa(s)\\
 &=\tr_h\kappa(0)+s\bigl(\tr_h\kappa'(0)
       -\langle c_{\rho_0},\kappa(0)\rangle_h\bigr)+O(s^2).
 \end{aligned}
$$
Both $s_1$ and $\tr_h\kappa'(0)$ are constant along the fibers. We then
apply $Q$ to the two expansions and then apply $-L^{-1}$, to
get precisely the two functions in \eqref{eq:relative-leading}.
Consequently,
$$
 x_t=t\bigl(u_0[h_t],z_0[h_t]\bigr)+O(t^2).
$$
In particular, $t^{-1}W_t\to-\mathcal G Q q_{\omega_B}$ smoothly.

\medskip
\noindent\emph{Step 4. The higher order coefficients and the remainder.}

Suppose we have found $x_1[h],\ldots,x_{N-1}[h]$ such that, with
$$
 p_{N-1}(s,h)=\sum_{i=1}^{N-1}s^i x_i[h],
$$
we have
$$
 \mathcal E_h(s,p_{N-1}(s,h))=O(s^N),\qquad
 e_t:=x_t-p_{N-1}(t,h_t)=O(t^N).
$$
Step 3 proves these estimtes for $N=2$, with
$x_1[h]=(u_0[h],z_0[h])$. Let $A_N[h]$ be the coefficient of
$s^N$ in the first expression.  Using Taylor's formula, we have 
$$
 \mathcal E_h(s,p_{N-1}(s,h))=s^N A_N[h]+O(s^{N+1}).
$$
Adding $s^N x_N[h]$ to the polynomial changes this coefficient by
$Lx_N[h]$, by \eqref{eq:exp-difference}. We therefore choose
\begin{equation}\label{eq:exp-recursion}
 x_N[h]=-L^{-1}A_N[h].
\end{equation}
This amounts to solving two Poisson equations on each fiber.
Note that the right hand sides have zero average since both components of
$\mathcal E_h$ are in the image of $Q$.

It remains to check that the new polynomial approximates the given
solution to one higher order. Only now do we set $s=t$ and $h=h_t$.
Subtracting the equation for $p_{N-1}(t,h_t)$ from the equation
for $x_t$ gives
$$
 Le_t=-t^N A_N[h_t]+O(t^{N+1}).
$$
In fact, both $x_t$ and $p_{N-1}(t,h_t)$ are $O(t)$, so the error
in replacing their difference in the equations by $Le_t$ is at
most $C_j t\|e_t\|_\ell$ in $C^j$, by \eqref{eq:exp-difference}.
The induction hypothesis in $C^\ell$ bounds this by $C_jt^{N+1}$.
Applying \eqref{eq:exp-inverse} now gives us
$$
 e_t=t^N x_N[h_t]+O(t^{N+1}),
$$
which completes the induction.  Note that in this argument we have taken
Taylor coefficients of the equations with $h$ fixed. We have used
no derivatives of $h_t$ with respect to $t$.

Writing $x_{j+1}[h]=(u_j[h],z_j[h])$ proves
\eqref{eq:relative-expansion}. Each step uses only finitely many
base derivatives of $h$, and the coefficients agree on overlaps
by uniqueness of the solutions with zero fiber average.
Multiplying \eqref{eq:relative-expansion} by $t$, we then get the expansions
of $Q(\varphi_t-t\psi)$ and $QF_t$ by \eqref{eq:decomposition}. Finally, substituting
\eqref{eq:relative-expansion} in \eqref{eq:direct-decomposition}, we get
\eqref{eq:intro-relative}.  Here we use the estimate for $W_t$
in $C^{k+2}$, since we apply $dd^c$ to $W_t$.
\end{proof}

\subsection{Full expansion for smooth fibrations}\label{sec:operators}
\label{sec:analytic}

We now assume that $\pi:X\to B$ is a smooth submersion and that
$B$ is smooth. On a regular tube the preceding argument determines
the expansion once the base metric $h_t$ is given. To determine
$h_t$ itself, we return to the two equations in
\eqref{eq:exact-system} and take their fiber averages. The resulting
equations are now defined on the whole compact base.

\begin{proof}[Proof of Theorem \ref{main:adiabatic}]
\emph{Step 1. The unknowns and the averaged equations.}

Let $\Delta_B=\Delta_{\omega_B}$ and let $\mathcal Q_B$ be the linear operator subtracting
the average on $B$ with respect to $\omega_B^m/m!$. Since adding
a constant to $b_t$ does not change $h_t$, we put
$$
 \eta_t=\mathcal Q_B(b_t-f),\qquad
 h_t=\omega_B+dd^c\eta_t.
$$
By the previous discussion, we have $\Delta_B\eta_t=\tr_{\omega_B}(h_t-\omega_B)\to0$
smoothly. Since $\eta_t$ has zero average, the elliptic estimates
on $B$ give $\eta_t\to0$ smoothly. Thus all four functions
$$
 x_t=(W_t,Z_t,\eta_t,\delta_t)
$$
tend to zero in every fixed $C^k$ norm.

In the proof of Theorem \ref{main:relative-expansion} we used
the averaged volume equation to eliminate $\delta_t$. Here we
keep this equation and regard $\delta_t$ as an unknown. Its
constant part is determined by the volume equation, so we do not
impose an extra normalization on $\delta_t$.

For $x=(W,Z,\eta,\delta)$ with $\Pi W=\Pi Z=0$ and
$\int_B\eta\,\omega_B^m=0$, put
$$
 h=\omega_B+dd^c\eta,\qquad \kappa=\omega_B+dd^c\delta.
$$
Writing $\mathscr D=\mathscr D(s,h,W)$ and
$\mathscr S=\mathscr S(s,h,W;\kappa,Z)$, set
$$
 \mathcal E(s,x)=
 \bigl(Q\mathscr D-sZ,\ Q\mathscr S,\
              \Pi\mathscr D-\delta,\ \mathcal Q_B\Pi\mathscr S\bigr).
$$
The first two components are the cscK equations with their fiber
averages subtracted as in the proof of Theorem \ref{main:relative-expansion}.   The last two are the averaged equations,
where we have also subtracted the base average in the last one
to remove the constant $\lambda_t$. Thus
$\mathcal E(t,x_t)=0$ by \eqref{eq:exact-system}.

\medskip
\noindent\emph{Step 2. Inverting the linearized equations.}

We now compute the linearization at $s=0$, $x=0$ in the direction
$(w,z,\xi,d)$. By \eqref{eq:volume-zero} and \eqref{eq:trace-zero},
the variations of $\mathscr D$ and $\mathscr S$ are
$$
 \dot{\mathscr D}=\Delta_B\xi+\Delta_Fw,\qquad
 \dot{\mathscr S}=\Delta_Bd-\Delta_B\xi+\Delta_Fz.
$$
Indeed, differentiating $\tr_h\kappa$ at $h=\kappa=\omega_B$
gives $\Delta_Bd$ from $\kappa$ and $-\Delta_B\xi$ from $h^{-1}$.
The variation of $\Delta_{A_W}$ makes no contribution since
$Z=0$ at the point of linearization.

The fiber Laplacians have zero fiber average and the base
Laplacians have zero base average. It follows that
$$
 L(w,z,\xi,d):=D_x\mathcal E(0,0)(w,z,\xi,d)
 =\bigl(\Delta_Fw,\Delta_Fz,\Delta_B\xi-d,\Delta_Bd-\Delta_B\xi\bigr).
$$
As before, we invert the first two components by applying
$\mathcal G$. For the last two, let $e,g$ be given functions on
$B$ with $\int_B g\,\omega_B^m=0$. We have to solve
$$
 \Delta_B\xi-d=e,\qquad
 \Delta_Bd-\Delta_B\xi=g.
$$
Adding the two equations eliminates $\xi$ and gives
$$
 (\Delta_B-1)d=e+g.
$$
This determines $d$ uniquely.  Integrating the equation then gives us
$\int_B(d+e)\,\omega_B^m=0$. Thus we can solve
$\Delta_B\xi=d+e$ with $\int_B\xi\,\omega_B^m=0$. This is the
place where we use the compactness of the base and the absence
of singular fibers.

\medskip
\noindent\emph{Step 3. Expansion of the four functions.}

By Lemma \ref{lem:parameter-green} and the fixed elliptic estimates
on $B$, the inverse just constructed satisfies
\eqref{eq:exp-inverse}. We take the norms of the first two
components on $X$ and those of the last two on $B$.
The estimate \eqref{eq:exp-difference} also holds for the present
$\mathcal E$, since the additional operations are differentiation
on the base and averaging over compact manifolds.

We can therefore apply the argument of Steps 2 and 4 in the proof
of Theorem \ref{main:relative-expansion}. More explicitly,
$\mathcal E(0,0)=0$ and $x_t\to0$ smoothly, so interpolation first
gives $x_t=O(t)$. If the first $j-1$ coefficients have been found,
we substitute their sum, with the corresponding powers of $s$,
into $\mathcal E$. Applying $-L^{-1}$ to the coefficient of $s^j$
in the resulting expression gives the next coefficient, as in
\eqref{eq:exp-recursion}. The same remainder estimate gives, for
every $N\ge1$ and $k\ge0$,
\begin{equation}\label{eq:direct-tuple-expansion}
 (W_t,Z_t,\eta_t,\delta_t)
 =\sum_{j=1}^N t^j(W_j,Z_j,b_j,d_j)+O_{C^k}(t^{N+1}).
\end{equation}
Since $h$ is now expressed in terms of the unknown $\eta$, there
is no longer a parameter $h_t$ in the coefficient calculation.
Therefore, all the coefficients in \eqref{eq:direct-tuple-expansion} are independent of $t$.

\medskip
\noindent\emph{Step 4. The first coefficient of the density.}

We shall show that $d_1=0$. To see the cancellation, we take the fiber
average of the original scalar curvature equation, keeping the
constant $\lambda_t$. At $h=\kappa=\omega_B$ and $W=Z=0$, the
determinant and trace calculations in Step 3 of the preceding
proof, together with \eqref{eq:cohomological-first-order}, give us
$$
 \begin{aligned}
 \mathscr D(t,\omega_B,0)&=t(q_{\omega_B}-s_1)+O(t^2),\\
 \mathscr S(t,\omega_B,0;\omega_B,0)-\lambda_t
                  &=t(s_1-q_{\omega_B})+O(t^2).
 \end{aligned}
$$
Note that the two terms of order $t$ have opposite signs.

We now substitute \eqref{eq:direct-tuple-expansion} into
\eqref{eq:exact-system}. The variations computed in Step 2 give
the remaining terms of order $t$. The terms $\Delta_FW_1$ and
$\Delta_FZ_1$ disappear upon taking the fiber average, and $tZ_t$
is already $O(t^2)$. Comparing the coefficients of $t$ gives us
$$
 \begin{aligned}
 \Delta_B b_1-d_1&=s_1-\Pi q_{\omega_B},\\
 \Delta_B d_1-\Delta_B b_1&=\Pi q_{\omega_B}-s_1.
 \end{aligned}
$$
Adding these equations, we get $(\Delta_B-1)d_1=0$. Hence $d_1=0$,
and consequently $b_1$ is determined by
\begin{equation}\label{eq:smooth-base-correction}
 \Delta_B b_1=s_1-\Pi q_{\omega_B},\qquad
 \int_B b_1\,\frac{\omega_B^m}{m!}=0.
\end{equation}
It follows that
$$
 F_t-\pi^*f=\pi^*\delta_t+tZ_t=O(t^2).
$$
Applying $-dd^c$ and using the estimate two derivatives higher, we get
$\Ric(\omega_t)+\pi^*\omega_B=O(t^2)$.

\medskip
\noindent\emph{Step 5. The coefficients of the metric.}

By \eqref{eq:direct-decomposition},
$$
 \omega_t=\pi^*\omega_B+t\rho_0+dd^c(\pi^*\eta_t+tW_t).
$$
Notice that $W_t$ is multiplied by $t$, while $\eta_t$ is not.
Thus the fiber correction first occurs at order $t^2$.
Substituting \eqref{eq:direct-tuple-expansion} in $C^{k+2}$ gives
\eqref{eq:expansion} in $C^k$, with
$$
 \Xi_1=\rho_0+\pi^*dd^cb_1,\qquad
 \Xi_j=dd^c(\pi^*b_j+W_{j-1})\quad (j\ge2).
$$
For example, since $h_t\to\omega_B$, \eqref{eq:relative-leading}
gives $W_1=-\mathcal G Qq_{\omega_B}$ and hence
$$
 \Xi_2=dd^c\bigl(\pi^*b_2-\mathcal G Qq_{\omega_B}\bigr).
$$
Finally,  as $\rho_0=\theta+dd^c\psi$ represents $\gamma$ and
restricts to $\sigma_b$ on $Y_b$, the same is true of $\Xi_1$,
and hence all the higher coefficients are exact. This concluses the proof of Theorem \ref{thm:smooth-submersion}.
\end{proof}

We collect a few consequences of the first terms of the expansion.

\begin{corollary}[First-order estimates for smooth fibrations]
\label{thm:smooth-submersion-rates}
Put $\beta=\pi^*\omega_B$ and let $b_1$ be given by
\eqref{eq:smooth-base-correction}. Under the assumptions of
Theorem \ref{main:adiabatic}, for every fixed $k\ge0$ we have
on $X$
\begin{equation}\label{eq:global-h-rate}
 \begin{aligned}
 h_t&=\omega_B+tdd^cb_1+O_{C^k}(t^2),\\
 F_t-\pi^*f&=O_{C^k}(t^2),\\
 \omega_t&=\beta+t(\rho_0+\pi^*dd^cb_1)+O_{C^k}(t^2).
 \end{aligned}
\end{equation}
Moreover,
$$
 \begin{aligned}
 (1-Ct)(\beta+t\rho_0)&\le\omega_t\le(1+Ct)(\beta+t\rho_0),\\
 \varphi_t-(\pi^*f-\sup_Bf)&=O_{C^k}(t),\\
 \Ric(\omega_t)+\beta&=O_{C^k}(t^2),\qquad
 \sup_X|\Ric(\omega_t)+\beta|_{\omega_t}\le Ct.
 \end{aligned}
$$
For every $j\ge0$,
\begin{equation}\label{eq:curvature-scale}
 \sup_X|\nabla_{g_t}^{\,j}\Rm(g_t)|_{g_t}
                   \le C_jt^{-1-j/2}.
\end{equation}
\end{corollary}

\begin{proof}
The first equation of \eqref{eq:global-h-rate} follows from
$\eta_t=tb_1+O(t^2)$ in \eqref{eq:direct-tuple-expansion}.
The other two equations and the fixed norm estimate for the Ricci
form follow from Theorem \ref{main:adiabatic}.

By \eqref{eq:decomposition}, for some constant $C_t$ we have
$$
 \varphi_t=\pi^*f+C_t+\pi^*\eta_t+t\psi+tW_t
           =\pi^*f+C_t+t(\psi+\pi^*b_1)+O(t^2).
$$
Taking the supremum and using $\sup_X\varphi_t=0$, we get
$C_t=-\sup_B f+O(t)$. This proves the assertion about $\varphi_t$.

To compare $\omega_t$ with $\omega_t^0=\beta+t\rho_0$, observe
that the term $t\pi^*dd^cb_1$ has only horizontal components.
Its norm with respect to $\omega_t^0$ is therefore $O(t)$.
For the remainder in \eqref{eq:global-h-rate} we may lose a
factor of $t^{-1}$ in the vertical components, but the remainder
is $O(t^2)$ in a fixed norm. Hence
$|\omega_t-\omega_t^0|_{\omega_t^0}\le Ct$, which implies the
two-side bound. The same argument works for the Ricci
error, we get $|\Ric(\omega_t)+\beta|_{\omega_t}\le Ct$.

Finally, use the maps $\Phi_{t,b}(\zeta,y)=(b+\sqrt t\,\zeta,y)$
from the proof of Theorem \ref{thm:intro-smooth}. The metrics
$t^{-1}\Phi_{t,b}^*g_t$ are uniformly equivalent to a fixed product
metric and have bounded derivatives of every order. The same is
true of their inverses. Consequently their curvature tensors and
all covariant derivatives of the curvature are uniformly bounded.
Since
$$
 |\nabla^j\Rm(t^{-1}g_t)|_{t^{-1}g_t}
   =t^{1+j/2}|\nabla^j\Rm(g_t)|_{g_t},
$$
we obtain \eqref{eq:curvature-scale} by scaling back.
\end{proof}

We remark that the rate $t^{-1}$ for the curvature is sharp in general,  as is easily seen from the product example.

\begin{remark}\label{rem:adiabatic}
For smooth fibrations one can also obtain the expansion by an
adiabatic construction, following Fine \cite{Fine} and
Dervan-Sektnan \cite{DS,DSosc}. In that approach one first
constructs approximate solutions to arbitrarily high order.
Working with the scalar curvature equation leads to the operators
$\Delta_B^2-\Delta_B$ on the base and $\Delta_F^2$ on the fibers.
One then uses an inverse estimate for the linearized scalar
curvature operator to obtain an exact solution. Here we start
with the given cscK metrics. Theorem \ref{thm:intro-smooth} supplies
the initial control of the remainders, and keeping $F_t$ as a
second unknown function allows us to determine the coefficients by solving
second order equations directly.
\end{remark}

\end{document}